\documentclass[11pt]{article}

\usepackage{amsfonts}
\usepackage{stmaryrd}
\usepackage{latexsym}
\usepackage{amssymb}
\usepackage{mathrsfs}
\usepackage{dsfont}
\usepackage{amsmath}
\usepackage{amsthm}
\usepackage{cases}
\usepackage{extarrows}

\usepackage[german,english]{babel}

\usepackage[square, comma, sort&compress, numbers]{natbib}

\usepackage{fancyhdr}
\usepackage{geometry}
\usepackage{color}
\usepackage{epstopdf}
\usepackage{graphicx}
\usepackage{subfigure}

\usepackage{enumerate}

\theoremstyle{plain}
\newtheorem{theorem}{Theorem}[section]

\newtheorem{corollary}[theorem]{Corollary}
\newtheorem{lemma}[theorem]{Lemma}

\newtheorem{remark}[theorem]{Remark}
\newtheorem{definition}[theorem]{Definition}

\numberwithin{equation}{section}

\usepackage{hyperref}

\begin{document}

\title{${\rm P}$-generalized determinant representation of the Moore--Penrose inverse over quaternions  with applications}

\author{{\ Jiale Gao$^{a}$,    Qing-Wen Wang$^{a,b}$\footnote{Corresponding author:  Qing-Wen Wang; Email: wqw@shu.edu.cn}}
\\ {\small$^{a}$Department of Mathematics, Shanghai University, Shanghai 200444, China}
\\
{\small $^b$National Key Laboratory of Maritime Unmanned Swarm Intelligence,} \\ {\small Shanghai University, Shanghai 200444, China}
}

\date{}

\maketitle

\begin{abstract}
Determinantal representations of generalized inverses are a classical topic in generalized inverse theory.
Building on the \(\rm P\)-generalized determinant framework over quaternions,
we establish an expansion theorem for the characteristic polynomial of an arbitrary  square quaternion matrix, regardless of the choice of cycle representation rule.
Using this expansion theorem,  we derive the $\rm P$-generalized determinant representation of the Moore--Penrose inverse of a quaternion matrix.
We then apply this representation to three classes of special quaternion matrices derived from $\phi$-Hermitian and $\phi$-skew-Hermitian matrices, obtaining the determinantal representations of their Moore--Penrose inverses.
Our results mainly extend those of I. I. Kyrchei in [Linear Multilinear Algebra, 2011, 59(4):413--431] and [Adv. Appl. Clifford Algebras, 2019, 29:56].
\end{abstract}



\section{Introduction}

The Moore--Penrose (MP) inverse of a matrix was first introduced by Moore in 1920 \cite{Moore1920Reciprocal} and subsequently redefined by Penrose in 1955 \cite{Penrose1955Generalized}. Since then, the theory of generalized inverses has flourished and found wide applications in network theory, finite Markov chains, difference equations,  Sylvester-type equations, numerical computation, classical mechanics, theoretical physics, and experimental data analysis; see \cite{BenIsrael2003Generalized,Wang2018Generalized,Wang2026Review,Baksalary2021The}.

Determinantal representations of generalized inverses over a field have become an active research direction in generalized inverse computations.
Three main approaches have been developed for this purpose.
The first approach constructs an invertible matrix from an auxiliary matrix, whose determinantal representation yields that of the corresponding generalized inverse, e.g.,
the MP inverse and the weighted MP inverse \cite{Wang1986Cramer},
the Drazin inverse and the group inverse \cite{Wang1989Cramer},
and the outer inverse with prescribed range and null space \cite{Chen1993Cramer},
as detailed in \cite[Section 3.4]{Wang2018Generalized}.
The second approach combines classical determinantal identities \cite{Brualdi1983Determinantal},
such as the Jacobi identity and the Cauchy--Binet formula, with the full-rank factorization of generalized inverses to characterize their minors and determinantal representations,
e.g.,
the reflexive inverse \cite{Miao1993Reflexive,Bapat1990Generalized},
the MP inverse \cite{BenIsrael1993Minors},
the weighted MP inverse \cite{Stanimirovic1994Determinantal},
the Drazin inverse \cite{Stanimirovic2000Fullrank},
the outer inverse with prescribed range and null space \cite{Yu2009Determinantal,Sheng2007Fullrank},
and the weighted generalized inverse \cite{Liu2009Determinantal},
as detailed in \cite[Section 3.5]{Wang2018Generalized}.
The third approach exploits the limit representation of generalized inverses together with the expansion theorem of the characteristic polynomial to obtain their determinantal representations, e.g.,
the MP inverse \cite{Kyrchei2008Analogs},
the Drazin inverse \cite{Kyrchei2013Explicit},
and the outer inverse with prescribed range and null space \cite{Liu2012Analog};
see also \cite{Kyrchei2015Cramer}.
These determinantal representations have been further applied to characterize mixed generalized inverses \cite{Mosic2021Representations,Kyrchei2020DeterminantalWeighted}
and to derive explicit representations of solutions to matrix equations \cite{Kyrchei2012Analogs,Kyrchei2020DSolution}.

The theory of generalized inverses, originally developed for matrices over fields, has also been extended to more general algebraic structures such as semigroups, rings, and skew fields \cite{CvetkovicIlic2017Algebraic,Zhuang2011Introduction,chen2024algebraic}.
Among these structures, the quaternions,
the classical example of a skew field,
were introduced by Hamilton in 1843 \cite{Hamilton1853Lectures}
and have found a wide range of applications
in quantum mechanics \cite{Adler1995Quaternionic}, color image processing \cite{Grigoryan2018Quaternion}, computer graphics \cite{Vince2021Quaternions}, signal processing \cite{Ell2014Quaternion}, and aerospace engineering \cite{Kuipers1999Quaternions}.
Since the quaternions possess both proper regularity and von Neumann regularity,
the MP inverse of every quaternion matrix exists and is unique \cite{Han1992Generalized}.

However, the noncommutativity of quaternions
makes the theory of quaternion determinants particularly challenging:
many definitions have been proposed and subsequently questioned,
motivating new approaches to address their shortcomings \cite{Aslaksen1996Quaternionic,Cohen2000Quaternionic,Dyson1972Quaternion}.
It was not until 2008 that Kyrchei \cite{Kyrchei2008C,Kyrchei2012T} proposed the theory of row-column determinants over quaternions,
which gives an equivalent characterization of quaternion determinants via cofactor expansion along a row or a column,
and consequently yields a determinantal representation of the inverse of an invertible quaternion matrix.
This theory has significantly advanced the study of determinantal representations of generalized inverses over quaternions \cite{Kyrchei2026}.

In 2011, Kyrchei \cite{Kyrchei2011DeterminantalMP} was the first to provide a determinantal representation of the MP inverse of a quaternion matrix in terms of row-column determinants and the limit representation of the MP inverse.
This result was further applied
to solve Sylvester-type quaternion matrix equations \cite{kyrchei2019crameretaHer} and to obtain determinantal representations of various generalized inverses over quaternions  \cite{Kyrchei2019DeterminantalQuaternion,Kyrchei2020Weighted}.
 Alternatively, determinantal representations of quaternion generalized inverses can be constructed  via auxiliary matrices, e.g.,
the Drazin inverse and the weighted Drazin inverse \cite{Song2013Characterization},
 and the outer inverse  with prescribed range and null space \cite{Song2011Cramer,Song2012Determinantal}.
However, the required auxiliary matrices are often difficult to obtain \cite{kyrchei2019crameretaHer}.
For more on determinantal representations of quaternion generalized inverses, see \cite{Kyrchei2026}.

Recently, Wang and Gao \cite{PgeneralizedDetQuat,gao2026double}
introduced the \(\rm P\)-generalized determinant over quaternions and
applied it to Cramer's rule for quaternion equations
and to color image encryption and decryption.
The \(\rm P\)-generalized determinant  unifies several  classical quaternion determinants: the Moore determinant \cite{Moore1922Determinant}, the Xie determinant \cite{Xie1980Determinants,Xie1980Expansion}, the Chen determinant \cite{Chen1991Definition}, and the row-column determinants.
It retains many desirable properties of these determinants
while substantially relaxing the stringent restrictions on the order of products.
Inspired by research on determinantal representations of generalized inverses,
this paper establishes the determinantal representation of the MP inverse of an arbitrary quaternion matrix within the framework of the \(\mathrm{P}\)-generalized determinant.
Our main contributions are summarized as follows:
\begin{enumerate}[(1)]
  \item
Under any cycle representation rule,  we prove the expansion theorem
for the characteristic polynomial of an arbitrary square quaternion matrix,  thereby extending \cite[Theorem 3.7]{Kyrchei2011DeterminantalMP}.

  \item
By combining the limit representation of the MP inverse and
the expansion theorem for the characteristic polynomial,
we derive the \(\mathrm{P}\)-generalized determinant representation of
the MP inverse over quaternions,
thereby extending \cite[Theorem 4.5]{Kyrchei2011DeterminantalMP}.

  \item

  Applying the \(\mathrm{P}\)-generalized determinant representation of the MP inverse, we derive determinantal representations for the MP inverses of three classes of quaternion matrices, namely \(\phi(\overline{A})\), \(A_{\phi}\), and \(-A_{\phi}\), which arise from \(\phi\)-Hermitian and \(\phi\)-skew-Hermitian ones, thereby extending several existing results in \cite{kyrchei2019crameretaHer}.

\end{enumerate}

The remainder of this paper is organized as follows.
Section \ref{Preliminariessection} collects the necessary notations, definitions, and lemmas.
Section \ref{MPdecsection} presents the expansion theorem for the characteristic polynomial of quaternion matrices
and the ${\rm P}$-generalized determinant representation of the MP inverse. Section \ref{Applicationssection}  derives the determinantal representations
of  $\phi(\overline{A})$, $A_{\phi}$, and $-A_{\phi}$. Section \ref{conclutionsection} concludes the paper.

\section{Preliminaries}\label{Preliminariessection}

This section reviews the notations, definitions, and lemmas used throughout the paper.   Let $[n]=\{1,2,\ldots,n\}$, let $S_n$ be the symmetric group on $[n]$, and let $\mathcal{Q}([n])=\{Q\subseteq[n]\mid Q\neq\emptyset\}$. For $\sigma\in S_n$ with disjoint cycle decomposition $\sigma=C_1C_2\cdots C_r$, let $\mathrm{sgn}(\sigma)=(-1)^{n-r}$ denote the sign of $\sigma$, and let $\mathrm{cyc}(\sigma)=\{C_1,C_2,\ldots,C_r\}$. For a cycle $C\in S_n$, let $\mathrm{supp}(C)=\{i\in[n]\mid C(i)\neq i\}\subseteq[n]$ be the support of $C$, and let $|\mathrm{supp}(C)|$ be the length of $C$.
For \(1\le r\le m\), let
$
I_{r,m}=\{\alpha\mid \alpha=(\alpha_1,\ldots,\alpha_r),\ 1\le\alpha_1<\cdots<\alpha_r\le m\}
$,
\(I_{r,m}\{i\}=\{\alpha\mid \alpha\in I_{r,m},\ i\in\alpha\}\),
and  $I_{r,[m]\setminus\{i\}}=I_{r,m}\setminus I_{r,m}\{i\}$, where \(i\in[m]\).
To distinguish row and column indices,
we also define, for \(1\le r\le n\),
$
J_{r,n}=\{\alpha\mid \alpha=(\alpha_1,\ldots,\alpha_r),\ 1\le\alpha_1<\cdots<\alpha_r\le n\},
$
and \(J_{r,n}\{j\}=\{\alpha\mid \alpha\in J_{r,n},\ j\in\alpha\}\), where \(j\in[n]\).
Let $\mathbb{R}$ and $\mathbb{C}$ denote the fields of real and complex numbers, respectively.
The quaternion skew field is
\begin{equation*}
  \mathbb{H} = \{ q_1 + q_2 \mathbf{i} + q_3 \mathbf{j} + q_4 \mathbf{k} \mid \mathbf{i}^2 = \mathbf{j}^2 = \mathbf{k}^2 = \mathbf{ijk} = -1,\ q_1,q_2,q_3,q_4 \in \mathbb{R} \}.
\end{equation*}
For $q=q_1+q_2\mathbf{i}+q_3\mathbf{j}+q_4\mathbf{k}\in\mathbb{H}$, let $\overline{q}=q_1-q_2\mathbf{i}-q_3\mathbf{j}-q_4\mathbf{k}$ and $|q|=\sqrt{q_1^2+q_2^2+q_3^2+q_4^2}$ denote the conjugate and modulus of $q$, respectively.
Let $\mathbb{F}^{m\times n}$ denote the set of all $m\times n$ matrices over $\mathbb{F}$, where $\mathbb{F}$ is $\mathbb{R}$, $\mathbb{C}$, or $\mathbb{H}$.
For $A\in\mathbb{H}^{m\times n}$,
let $\overline{A}$, $A^T$, $A^*$, ${\rm rank}(A)$, and $\mathcal{R}_{r}(A)$ denote the conjugate, transpose, conjugate transpose, rank (namely the right column rank \cite{gao2026double}), and right column space of $A$, respectively;
let $A_{i.}(b)$ (resp.\ $A_{.j}(b)$) denote the matrix obtained by replacing the $i$-th row (resp.\  $j$-th column) of $A$ with $b\in\mathbb{H}^{1\times n}$ (resp.\ $b\in\mathbb{H}^{m\times 1}$ );
let $A^{ij}\in\mathbb{H}^{(m-1)\times(n-1)}$ denote the matrix obtained from $A$ by deleting its $i$-th row and the $j$-th column; let $a_{i\cdot}$ and $a_{\cdot j}$ denote the $i$-th row and $j$-th column of $A$, respectively; let $a_{i\cdot}^{*}$ and $a_{\cdot j}^{*}$ denote the $i$-th row and $j$-th column of $A^{*}$, respectively;
let $A^{\alpha}_{\beta}\in\mathbb{H}^{k\times k}$ denote the submatrix of $A$ with rows indexed by $\alpha=\{\alpha_1,\ldots,\alpha_k\}\subseteq[m]$ and columns indexed by $\beta=\{\beta_1,\ldots,\beta_k\}\subseteq[n]$;
let $A_{\beta}\in\mathbb{H}^{m\times k}$ denote the submatrix of $A$ with columns indexed by $\beta=\{\beta_1,\ldots,\beta_k\}\subseteq[n]$.
For any matrix \(B\in\mathbb{H}^{m\times n}\), let \(B_{\cdot j}\) denote the \(j\)-th column of \(B\).
Let \(I_n\) denote the identity matrix of order \(n\),
and let \(0\) denote the zero matrix of appropriate size.
Let the unique solution $X\in\mathbb{H}^{n\times m}$ to the matrix equations
\begin{equation*}
  AXA=A,\quad XAX=X,\quad (AX)^*=AX,\quad (XA)^*=XA
\end{equation*}
be the MP inverse of $A$, denoted by $A^{\dag}$  \cite{Penrose1955Generalized,Han1992Generalized}.
Let ${\rm det}_{\mathbb{C}}(A)$ denote the determinant of a complex matrix $A\in\mathbb{C}^{n\times n}$.
Let ${\rm span}_{r}\{v_1,v_2,\ldots,v_k\}\subseteq\mathbb{H}^{n\times1}$ denote the right subspace spanned by all right linear combinations of $v_i\in\mathbb{H}^{n\times1}$ ($i=1,2,\ldots,k$).
Furthermore, we adopt the convention that all submatrices retain the row and column indices of the original matrix and are not reindexed.

\begin{definition}\cite{PgeneralizedDetQuat}
Let $S_n$ be the symmetric group on the set $[n]$.
\begin{enumerate}[(1)]
  \item
Define a function
\begin{equation*}
  {\mathrm{sel}}:\mathcal{Q}([n])\to[n],
\end{equation*}
such that ${\mathrm{sel}}(Q)\in Q$ for every nonempty $Q\in\mathcal{Q}([n])$.
We call this function a selector on $\mathcal{Q}([n])$ and refer to ${\mathrm{sel}}(Q)$ as the selected element of $Q$.

\item
Let $\vartriangle$ be a strict total order on $[n]$, and let $  {\mathrm{sel}}$ be a selector on $\mathcal{Q}([n])$.  For
  $\sigma\in S_n$,
define a strict total order $\mathrel{\curlywedge}_{\vartriangle}$  on $\mathrm{cyc}(\sigma)$ by
\begin{equation*}
  C\,\mathrel{\curlywedge}_{\vartriangle}\,D \iff
  {\rm sel}(\mathrm{supp}(C))\,  \vartriangle  \,{\rm sel}(\mathrm{supp}(D)),
\end{equation*}
where $C,D\in\mathrm{cyc}(\sigma)$ are two distinct cycles.
 To emphasize its dependence on $\mathrm{cyc}(\sigma)$, $\vartriangle$ and $  {\mathrm{sel}}$, we also write this order as ${\curlywedge}_{\vartriangle}\big(\mathrm{cyc}(\sigma), \vartriangle,  {\mathrm{sel}}\big)$.

\end{enumerate}
\end{definition}

\begin{definition}\cite{PgeneralizedDetQuat}
Let $S_n$ be the symmetric group on the set $[n]$.
\begin{enumerate}[(1)]
\item
 Let $ {\mathrm{first}}$ be a selector on  $\mathcal{Q}([n])$,
 let  $\triangleleft$ be a strict total order on $[n]$, and let
$\prec_{\triangleleft}:= \prec_{\triangleleft}\big(\mathrm{cyc}(\sigma), \triangleleft, {\mathrm{first}}  \big) $ for $\sigma\in S_n$.
 Define  the left-order representation of the cycle $C\in\mathrm{cyc}(\sigma)$  based on the selector  ${\rm first}$ by
\begin{equation*}
 C_{\mathfrak{l}}= \big(c,
\sigma(c), \sigma^2(c), \dots ,
\sigma^{|\mathrm{supp}(C)|-1}(c)\big),
\end{equation*}
where $c={\mathrm{first}}(\mathrm{supp}(C))$.
 Furthermore, define the left-order cycle representation of the permutation $\sigma$ based on the selector ${\rm first}$ and the strict total order $\prec_{{\triangleleft}} $ by
\begin{equation}\label{cicdecsigmapereq}
  \sigma_l={(C_1)}_{\mathfrak{l}} (C_2)_{\mathfrak{l}}
\dots(C_k)_{\mathfrak{l}},
\end{equation}
where $C_1,\dots,C_k$ are all cycles of $\sigma$, arranged in increasing order
with respect to $\prec_{\triangleleft}$, i.e.,
\begin{equation*}
C_1\prec_{\triangleleft} C_2\prec_{\triangleleft}\cdots\prec_{\triangleleft} C_k.
\end{equation*}
 The rule that determines the left-order cycle representation  \eqref{cicdecsigmapereq}  of every permutation in $S_n$, based on the selector ${\rm first}$ and the strict total order $\prec_{{\triangleleft}}$, is called a left-order cycle representation rule. It is denoted by ${\rm P}_l(S_n,{\rm first},\prec_{{\triangleleft}})$ and abbreviated as ${\rm P}_l$.
    In particular, if, for every $\sigma\in S_n$, the selected element of the cycle $(C_1)_\mathfrak{l}$ in \eqref{cicdecsigmapereq} is fixed at a prescribed element $i\in[n]$, then this rule is denoted by ${\rm P}_{l\text{-}i}$.

\item
 Let $ {\mathrm{last}}$ be a selector on  $\mathcal{Q}([n])$,
let  $\triangleright$  be a  strict total order   on $[n]$,
 and let $\succ_{{\triangleright}}:=
 \succ_{{\triangleright}}
 \big(\mathrm{cyc}(\sigma),
 \triangleright, {\mathrm{last}}  \big) $ for $\sigma\in S_n$.
Define the right-order representation of the cycle $D \in\mathrm{cyc}(\sigma)$ based on the selector  ${\rm last}$ by
\begin{equation*}
 D_{\mathfrak{r}}= \big(
\sigma^{|\mathrm{supp}(D)|-1}(d) ,\dots , \sigma^2(d) , \sigma(d) , d  \big),
\end{equation*}
where $d={\mathrm{last}}(\mathrm{supp}(D))$.
 Furthermore, define the right-order cycle representation of the permutation $\sigma$ based on the selector ${\rm last}$ and the strict total order $\succ_{{\triangleright}}$ by
\begin{equation}\label{sigmadecrighteq}
  \sigma_r=(D_k)_{\mathfrak{r}} \dots (D_2)_{\mathfrak{r}} {(D_1)}_{\mathfrak{r}} ,
\end{equation}
where $D_1,\dots,D_k $ are all cycles of $\sigma$,
 arranged in decreasing order with respect to $\succ_{{\triangleright}}$, i.e.,
 \begin{equation*}
 D_k\succ_{{\triangleright}}  \ldots \succ_{{\triangleright}}
 D_2\succ_{{\triangleright}} D_1.
\end{equation*}
The rule that determines the right-order cycle representation \eqref{sigmadecrighteq} of every permutation in $S_n$, based on the selector ${\rm last}$ and the strict total order $\succ_{{\triangleright}}$, is called a right-order cycle representation rule. It is denoted by ${\rm P}_r(S_n,{\rm last},\succ_{{\triangleright}})$ and abbreviated as ${\rm P}_r$.
In particular, if, for every $\sigma\in S_n$, the selected element of the cycle $(D_1)_\mathfrak{r}$ in \eqref{sigmadecrighteq} is fixed at a prescribed element $j\in[n]$, then this rule is denoted by ${\rm P}_{r\text{-}j}$.

\item
The left-order cycle representation rule ${\rm P}_l$ and the right-order cycle representation rule ${\rm P}_r$ are collectively referred to as cycle representation rules (or simply rules) and denoted generically by ${\rm P}$.

\end{enumerate}

\end{definition}

Unless otherwise stated, we use ${\rm P}$, ${\rm P}_r$, and ${\rm P}_l$ to denote the cycle, right-order cycle, and left-order cycle representation rules, respectively.

\begin{definition}\cite{PgeneralizedDetQuat,gao2026double}
Let $S_n$ be the symmetric group on  $[n]$, and  $A=[a_{ij}]\in\mathbb{H}^{n\times n}$.
\begin{enumerate}[(1)]
  \item
   Let ${\rm P}_l={\rm P}_l( S_n, {\rm first}, \prec_{{\triangleleft}})$ be a left-order cycle representation rule.
Under the rule ${\rm P}_l$, suppose that the left-order cycle representation  of a permutation $\sigma\in S_n$ is
\begin{equation}\label{sigmmaldeceq}
  \sigma_l=(i_{k_1},i_{k_1+1},...,i_{k_1+v_1})(i_{k_2},i_{k_2+1},...,i_{k_2+v_2})...
  (i_{k_u},i_{k_u+1},...,i_{k_u+v_u}),
\end{equation}
where $i_{k_1},...,i_{k_1+v_1},...,i_{k_u},...,i_{k_u+v_u}\in[n]$ are fixed and mutually distinct. Let
\begin{equation}\label{fasiggmaldeceq}
  f_A(\sigma_l)=
  (a_{i_{k_1},i_{k_1+1}}a_{i_{k_1+1},i_{k_1+2}}...a_{i_{k_1+v_1},i_{k_1}})
\cdots
  (a_{i_{k_u},i_{k_u+1}}a_{i_{k_u+1},i_{k_u+2}}...a_{i_{k_u+v_u},i_{k_u}}).
\end{equation}
Then the ${\rm P}_l$-generalized determinant of $A$, denoted by
$\mathrm{GDet}_{{\rm P}_l}(A)$, is defined by
\begin{equation*}
  \mathrm{GDet}_{{\rm P}_l}(A)=
  \sum_{\sigma\in S_n}\mathrm{sgn}(\sigma)f_A(\sigma_l).
\end{equation*}

  \item
  Let ${\rm P}_r={\rm P}_r( S_n, {\rm last}, \succ_{{\triangleright}})$ be a right-order cycle representation rule.
      Under the rule ${\rm P}_{r}$, suppose that the right-order cycle representation  of a permutation $\sigma\in S_n$ is
\begin{equation*}
  \sigma_r=(j_{k_u+v_u},...,j_{k_u+1},j_{k_u})...(j_{k_2+v_2},...,j_{k_2+1},j_{k_2})(j_{k_1+v_1},...,j_{k_1+1},j_{k_1}),
\end{equation*}
where $j_{k_u+v_u},...,j_{k_u},...,j_{k_1+v_1},...,j_{k_1}\in[n]$ are fixed and mutually distinct.
Let
\begin{equation*}
  f_A( \sigma_r)= (a_{j_{k_u},j_{k_u+ v_u}}...a_{j_{k_u+2},j_{k_u+1}}a_{j_{k_u+1},j_{k_u}})\cdots
(a_{j_{k_1},j_{k_1+ v_1}}...a_{j_{k_1+2},j_{k_1+1}}a_{j_{k_1+1},j_{k_1}}).
\end{equation*}
Then the ${\rm P}_{r}$-generalized determinant of $A$,
denoted by
$ {\rm GDet}_{{\rm P}_r} (A)$,
is defined by
\begin{equation*}
 {\rm GDet}_{{\rm P}_r}
 (A)=\sum\limits_{\sigma\in S_n} {\rm sgn}(\sigma)   f_A( \sigma_r).
\end{equation*}

\item The ${\rm P}_l$-generalized determinant ${\rm GDet}_{{\rm P}_l}(A)$ and the ${\rm P}_r$-generalized determinant ${\rm GDet}_{{\rm P}_r}(A)$  are collectively called the ${\rm P}$-generalized determinants, denoted by ${\rm GDet}_{{\rm P}}(A)$.

\item If $A$ is Hermitian, then ${\rm GDet}_{{\rm P}}(A)$ is a real number independent of the choice of the cycle representation rule ${\rm P}$,
    denoted by ${\rm Det}(A)$.
  The determinant rank of the Hermitian matrix $A$, denoted by ${\rm rank}_D(A)$, is the largest integer $r$ such that $A$ has a nonzero principal minor of order $r$.
\end{enumerate}

\end{definition}

\begin{definition}\cite{PgeneralizedDetQuat}
Let ${\rm P}_l(S_n,\mathrm{first},\prec_{\triangleleft})$ be a left-order cycle representation rule,
let $\triangleright$ be the reverse order of $\triangleleft$
on $[n]$,
and let $\succ_{\triangleright}:= \succ_{\triangleright}\big(   \mathrm{cyc}(\sigma), \triangleright, \mathrm{first}  \big)$
for any $\sigma \in S_n$.
Then,   the rule
${\rm P}_r(S_n,\mathrm{first}, \succ_{\triangleright})$ is called the right-order cycle
representation rule associated with ${\rm P}_l$, and is denoted by $\mathrm{P}_{r'} = (\mathrm{P}_l)'$.
\end{definition}

\begin{definition}\cite{Kyrchei2008C}\label{varimdetremark}
Let  $A\in\mathbb{H}^{n\times n}$.
\begin{enumerate}[(1)]

\item\label{PGdetspecaseremarkitem4}
Let $i\in[n]$.
If
\begin{equation*}
  {\rm first}(Q)= \begin{cases}
i, & i\in Q,\\
\min(Q), & i\notin Q
\end{cases}
\end{equation*}
for $Q\in \mathcal{Q}([n])$, and the strict total order $\triangleleft$ on $[n]$ is defined by
$i\triangleleft i_1 \triangleleft i_2 \triangleleft \ldots \triangleleft i_{n-1}$ for $i_1, \ldots, i_{n-1} \in [n]\setminus \{i\}$ satisfying
$i_1 < i_2 < \ldots < i_{n-1}$,
then ${\rm rdet}_i(A):={\rm GDet}_{{\rm P}_{l\text{-}i}}(A)$.
\item\label{PGdetspecaseremarkitem5}
Let $j\in[n]$.  If
\begin{equation*}
  {\rm last}(Q)= \begin{cases}
j, & j\in Q,\\
\min(Q), & j\notin Q
\end{cases}
\end{equation*}
for $Q\in \mathcal{Q}([n])$, and the strict total order $\triangleright$ on $[n]$ is defined by
$j_{n-1}\triangleright \ldots \triangleright j_2 \triangleright j_1 \triangleright j$ for $j_{n-1}, \ldots, j_1 \in [n]\setminus \{j\}$ satisfying
$j_{n-1}>\ldots>j_2>j_1$,
then ${\rm cdet}_j(A):={\rm GDet}_{{\rm P}_{r\text{-}j}}(A)$.

\item
If $A\in\mathbb{H}^{n\times n}$ is Hermitian, then we denote  ${\rm det}(A):={\rm cdet}_j(A)={\rm rdet}_i(A)$ for any $i,j\in[n]$.
\end{enumerate}
\end{definition}

\begin{lemma}\cite[Theorem 3.6]{PgeneralizedDetQuat}\label{PgeneralizedDetQuatTH35}
Let $A=[a_{xy}]\in\mathbb{H}^{n\times n}$ for all $x,y\in[n]$.
Let $i \in [n]$, and let ${\rm P}_{r\text{-}i}(S_n, {\rm last}, \succ_{{\triangleright}})$ be a right-order cycle representation rule.
    Let $S_{n_1}$ is the symmetric group on the set $[n]_i=[n]\setminus\{i\}$.
Let
$    \operatorname{P}_{r_1}=\operatorname{P}_{r_1}(S_{n_1}, \operatorname{last}_1, \succ_{\triangleright_1})$
   be a right-order cycle representation rule,
   where $\operatorname{last}_1(Q)=\operatorname{last}(Q)$ for all $Q\in\mathcal{Q}([n]_i)$, and $\triangleright_1$ is a strict total order on $[n]_i$ defined by
$
  t_{n-1}\triangleright_1 \ldots \triangleright_1 t_2\triangleright_1 t_1
$
for   $t_{n-1},\ldots,t_1\in[n]_i$ satisfying
  $t_{n-1}\triangleright \ldots \triangleright t_2\triangleright t_1$.
For each $j \in  [n]_i$, let
\begin{equation}\label{PgeneralizedDetQuatTH35eq01}
    \operatorname{P}_{r\text{-}j}=\operatorname{P}
  _{r\text{-}j}(S_{n_1},\operatorname{last}_2,\succ_{\triangleright_2})
\end{equation}
  be a right-order cycle representation rule,
  where
  \[
  \operatorname{last}_2(Q)=
  \begin{cases}
  j, & j\in\operatorname{supp}(Q),\\
  \operatorname{last}(Q), & j\notin\operatorname{supp}(Q),
  \end{cases}
  \]
  for $Q\in\mathcal{Q}([n]_i)$, and $\triangleright_2$ is a strict total order on $[n]_i$ defined by
$
  d_{n-2}\triangleright_2 \ldots \triangleright_2 d_2\triangleright_2 d_1\triangleright_2 j
$
for  $d_{n-2},\ldots,d_2, d_1\in[n]_i\setminus \{j\}$ satisfying
$d_{n-2}\triangleright \ldots \triangleright d_2\triangleright d_1$.
Then
\begin{equation*}
  {\rm GDet}_{{\rm P}_{r\text{-}i}}(A)
  =L_{1i}a_{1i}+L_{2i}a_{2i}+\ldots+L_{ni}a_{ni},
\end{equation*}
where
\begin{equation*}
  L_{ji}=\begin{cases}
    {\rm GDet}_{{\rm P}_{r_1}}(A^{i,i}), & j=i,\\[1mm]
    -{\rm GDet}_{{\rm P}_{r\text{-}j}}\left((A_{j\cdot}(a_{i\cdot}))^{i,i}\right), & j \in  [n]_i.
  \end{cases}
\end{equation*}
\end{lemma}

\begin{lemma}\cite[Corollary 4.9]{PgeneralizedDetQuat}\label{PgeneralizedDetQuatcor49}
Let $A = A^* \in \mathbb{H}^{n\times n}$ and
$b_k \in \mathbb{H}$ for all $k\in [n]\setminus \{j\}$.
Then
 \begin{equation*}
   {\rm GDet}_{{\rm P}_{r\text{-}j}}\left(A_{\cdot j}\left(\sum\limits_{k=1,k\neq j}^{n} a_{\cdot k} \cdot b_k \right)\right)=0.
 \end{equation*}

\end{lemma}

\begin{lemma}\cite[Theorem 3.13]{Kyrchei2011DeterminantalMP}\label{Kyrchei2011DeterminantalMPTh313}
If $A\in\mathbb{H}^{m\times n}$,   then
\begin{equation*}
  A^{\dag}
=\lim_{\alpha\to 0}(\alpha I_n + A^{*}A)^{-1}A^{*},
\end{equation*}
where $\alpha $ is a positive real parameter.
\end{lemma}

\section{$\mathrm{P}$-generalized determinant representations of the MP inverse}\label{MPdecsection}
It is well known that
for any complex matrix \(A\in\mathbb{C}^{n\times n}\),
when the characteristic polynomial \(\det_{\mathbb{C}}(\lambda I_n-A)\) is expanded in descending powers of \(\lambda\),
the coefficient of \(\lambda^{n-k}\) equals \((-1)^k\) times the sum of all principal minors of \(A\) of order \(k\), where \(k=1,\ldots,n\).
This section begins by showing that the preceding conclusion can be generalized to arbitrary square quaternion matrices within the framework of the \(\mathrm{P}\)-generalized determinant.

\begin{definition}
Let $A\in \mathbb{H}^{n\times n}$, let $\lambda$ be a real variable, and let ${\rm P}$ be a cycle representation rule on $S_n$.
Then
\begin{equation}\label{GdetPcharpolymaineq}
 {\mathcal{X}}_{A, {\rm P}}(\lambda):=  {\rm GDet}_{\rm P} (\lambda I_n-A)
\end{equation}
is called the characteristic polynomial of $A$ with respect to the rule ${\rm P}$.
\end{definition}

\begin{definition}
Let $S_{{\alpha}}$ be the symmetric group on the set
  ${\alpha}:= \{\alpha_1,\alpha_2,\ldots,\alpha_k\}\subseteq [n]$ for
  $1\leq k \leq n$.
\begin{enumerate}[(1)]
  \item Let ${\rm P}_{l}={\rm P}_{l}(S_n, \operatorname{first}, \prec_{{\triangleleft}})$ be a left-order cycle representation rule.
Then, the restriction of the rule ${\rm P}_{l}$ to $S_{{\alpha}}$ is defined as a left-order cycle representation rule
      \begin{equation*}
        \operatorname{P}_{l}\mid_{\alpha}:=\operatorname{P}_{l}\mid_{\alpha}(S_{{\alpha}}, \operatorname{first}_{\alpha}, \prec_{\triangleleft_{\alpha}})
      \end{equation*}
     where $\operatorname{first}_{\alpha}(Q)=\operatorname{first}(Q)$ for $Q\in\mathcal{Q}({\alpha})$,
     and $\triangleleft_{\alpha}$ is a strict total order on ${\alpha}$ defined by
  \[
  t_{1}\triangleleft_{\alpha} t_2\triangleleft_{\alpha}\ldots\triangleleft_{\alpha} t_{k}
  \]
for  $t_{1},t_2,\ldots,t_{k}\in{\alpha}$ satisfying $t_{1}\triangleleft t_2\triangleleft\ldots\triangleleft t_{k}$.

  \item Let ${\rm P}_{r}={\rm P}_{r}(S_n, \operatorname{last}, \succ_{{\triangleright}})$ be a right-order cycle representation rule. Then,  the restriction of the rule ${\rm P}_{r}$ to $S_{{\alpha}}$ is defined as a right-order cycle representation rule
      \begin{equation*}
        \operatorname{P}_{r}\mid_{\alpha}:=\operatorname{P}_{r}\mid_{\alpha}(S_{{\alpha}}, \operatorname{last}_{\alpha}, \succ_{\triangleright_{\alpha}}),
      \end{equation*}
   where $\operatorname{last}_{\alpha}(Q)=\operatorname{last}(Q)$ for $Q\in\mathcal{Q}({\alpha})$, and $\triangleright_{\alpha}$ is a strict total order on ${\alpha}$ defined by
  \[
  t_{k} \triangleright_{\alpha} \ldots \triangleright_{\alpha} t_2\triangleright_{\alpha}  t_{1}
  \]
for $t_{k}, \ldots,t_{2},t_1 \in{\alpha}$ satisfying $t_{k} \triangleright \ldots \triangleright t_2\triangleright t_{1}$.

\item
 $\operatorname{P}_{l}\mid_{\alpha}$ and $\operatorname{P}_{r}\mid_{\alpha}$ are collectively called the restrictions of the cycle representation rule ${\rm P}$  to $S_{\alpha}$, and are simply denoted by ${\rm P}\mid_{\alpha}$.
\end{enumerate}
\end{definition}

\begin{theorem}\label{charapolyzhanGdetPTh}
Let $A\in \mathbb{H}^{n\times n}$, let $\lambda$ be a real variable,
and let ${\rm P}$ be a cycle representation rule on $S_n$.
Then
 \begin{equation*}
  \mathcal{X}_{A, {\rm P}}(\lambda)=  \lambda^{n} + d_1  \lambda^{n-1} +\cdots+  d_{n-1}  \lambda +d_n,
 \end{equation*}
where
\begin{equation*}
  d_k =  (-1)^k  \sum_{\alpha \in I_{k,n}} {\rm GDet}_{{\rm P}\mid_{\alpha}}(A^{\alpha}_{\alpha})
\end{equation*}
for $k=1,2,...,n$.
\end{theorem}

\begin{proof}
Assume that the rule ${\rm P}$ is a left-order cycle representation rule ${\rm P}_{l}(S_n, {\rm first}, \prec_{{\triangleleft}})$.
For any $k \in [n]$,  let
 $j_1,...,j_k ,i_1,...,i_{n-k}\in [n]$ satisfy
 \begin{equation}\label{j1jki1injkeq}
   i_1\, {\triangleleft}  \,i_2\,{\triangleleft}\, \ldots \, {\triangleleft} \, i_{n-k}, \quad
   \{j_1,\ldots,j_k  \}  \cup  \{ i_1,\ldots,i_{n-k}\} =[n],
 \end{equation}
and let $B \in \mathbb{H}^{n \times n}$ be given by
\begin{equation}\label{maBsatcondeq}
  B_{\cdot j_t}=  (-A)_{\cdot j_t},~ t=1,\ldots,k, \quad
  B_{\cdot i_s} =(\lambda I_{n})_{\cdot i_s}, ~s=1,\ldots,n-k .
\end{equation}
For any $\sigma \in S_n$, it follows from \eqref{maBsatcondeq} that
if there exists a 1-cycle  $(i_t) \notin \mathrm{cyc}(\sigma)$ for $1 \leq t \leq n-k$, then $  {f}_{B}(\sigma_l)  = 0 $.
Let $\mathcal{S}= \big\{ \sigma \in S_n ~|~   \{ (i_1),\ldots, (i_{n-k})\}  \subseteq  \mathrm{cyc}(\sigma) \big\}$,
and let ${S}_{\alpha}$ be the symmetric group on $\alpha:=\{ j_1,...,j_k\}$.
Define a map
\begin{equation*}
  \Psi: \mathcal{S} \rightarrow S_{\alpha}  \quad
\text{ by } \quad  \sigma\in \mathcal{S}  \mapsto \Psi(\sigma) \in S_{\alpha},
\end{equation*}
where  \(\Psi(\sigma)\) is the permutation in ${S}_{\alpha}$ obtained by removing the 1-cycles $(i_1),\dots,(i_{n-k})$ from the left-order cycle representation $\sigma_l$ of $\sigma\in\mathcal{S}$.
Then  $\Psi$ is a bijection.
For any $\sigma \in \mathcal{S}$,
we have
$
  {\rm sgn}(\sigma ) =   {\rm sgn}(\Psi(\sigma) ),
$
and  thus, by $\lambda \in \mathbb{R}$,  it follows that
\begin{equation*}
{\rm sgn}(\sigma)  \,f_{B}(\sigma_l) =
 {\rm sgn}\big(\Psi(\sigma)\big)    \,
f_{B^{\alpha}_{\alpha}}\big(\Psi(\sigma)\big) \ \lambda^{n-k}.
\end{equation*}
Therefore,
\begin{equation}\label{GdetPBsgnzhaneq}
  \begin{aligned}
 {\rm GDet}_{{\rm P}_l} B &=  \sum_{\sigma \in S_n}  {\rm sgn}(\sigma )f_{B}(\sigma_l) =  \sum_{\sigma \in \mathcal{S}}  {\rm sgn}(\sigma )f_{B}(\sigma_l) \\&=
\left( \sum_{\tau \in {S}_{\alpha} }
  {\rm sgn}(\tau )f_{B^{\alpha}_{\alpha}}(\tau) \right) \lambda^{n-k}
 = \left((-1)^{k}  \sum_{\tau \in {S}_{\alpha} }
  {\rm sgn}(\tau )f_{A^{\alpha}_{\alpha}}(\tau)  \right) \lambda^{n-k} .
\end{aligned}
\end{equation}
Let \(\mathcal{B}_k\) be the set of all matrices satisfying \eqref{maBsatcondeq} for all
\(j_1,\ldots,j_k,i_1,\ldots,i_{n-k}\in[n]\) satisfying \eqref{j1jki1injkeq}. Then \(\mathcal{B}_k\) has
$
C_n^k=\frac{n!}{k!(n-k)!}
$
elements, where \(!\) denotes  the factorial operation.
Define  a map
\begin{equation*}
  \Phi: ~\mathcal{B}_k \rightarrow  I_{k,n}\quad
\text{ by } \quad
  B \in \mathcal{B}_k  \mapsto    \Phi(B)=[j_1,\ldots,j_k] \in  I_{k,n}.
\end{equation*}
It follows that $\Phi$ is a bijection. Therefore, using \cite[Theorem 3.9]{PgeneralizedDetQuat} and \eqref{GdetPBsgnzhaneq}, we derive
\begin{align*}
  \mathcal{X}_{A, {\rm P}_l}(\lambda)& =
 {\rm GDet}_{{\rm P}_l} (\lambda I_n-A)=
  \lambda^n +  \sum_{k=1}^{n} \left( \sum_{B \in \mathcal{B}_k}  {\rm GDet}_{{\rm P}_l }B\right)
  \\&=   \lambda^n +
 \sum_{k=1}^{n}  \left(\sum_{B \in \mathcal{B}_k}  \left  ( (-1)^{k}  \sum_{\tau \in {S}_{\alpha} }
  {\rm sgn}(\tau )f_{A^{\alpha}_{\alpha}}(\tau)  \lambda^{n-k}\right ) \right)
    \\&=   \lambda^n +
 \sum_{k=1}^{n} (-1)^{k} \left(\sum_{B \in \mathcal{B}_k}  {\rm GDet}_{{\rm P}_{l}\mid_{\alpha}}(A^{\alpha}_{\alpha})\right)\lambda^{n-k}
\\&  =  \lambda^n +  \sum_{k=1}^{n} \left((-1)^k  \sum_{\alpha \in I_{k,n}} {\rm GDet}_{{\rm P}_{l}\mid_{\alpha}}(A^{\alpha}_{\alpha})\right)  \lambda^{n-k}.
\end{align*}
If the rule \({\rm P}\) is a right-order cycle representation rule, then the proof is analogous and is therefore omitted.
\end{proof}

\begin{remark}
In particular,  for a Hermitian matrix \(A\in\mathbb{H}^{n\times n}\),
the polynomial in the real variable $\lambda$,
\begin{equation*}
  \mathcal{X}_{A}(\lambda):= {\rm Det}(\lambda I_{n}-A),
\end{equation*}
is called the characteristic polynomial  of  \(A\);
see \cite[Definition 3.5]{Kyrchei2011DeterminantalMP}.
Using Theorem \ref{charapolyzhanGdetPTh} and \cite[Theorem 4.1]{PgeneralizedDetQuat}, we  directly obtain
\begin{equation}\label{quamHerchapolyeq}
 \mathcal{X}_A(\lambda)=  \lambda^{n} + d_1  \lambda^{n-1} +\cdots+  d_{n-1}  \lambda +d_n,
\end{equation}
where
$
    d_k =  (-1)^k  \sum_{\alpha \in I_{k,n}} {\rm Det}(A^{\alpha}_{\alpha}).
$
Furthermore,  applying the invariance of the \({\rm P}\)-generalized determinants of a Hermitian quaternion matrix
to \eqref{quamHerchapolyeq} yields  \cite[Theorem 3.7]{Kyrchei2011DeterminantalMP} immediately.
\end{remark}

\begin{corollary}\label{GdetplaAAajexpcorllary}
Let $A \in \mathbb{H}^{m \times n}$, $i \in [n]$, $j \in [m]$, and $\lambda \in \mathbb{R}$. Then
\begin{equation*}
  {\rm GDet}_{{\rm P}}
   \left( (\lambda I_n+A^*A)_{\cdot i}(a_{\cdot j}^*) \right)
   =  c_1^{(ij)} \lambda^{n-1} +  c_2^{(ij)} \lambda^{n-2} + \cdots +  c_{n-1}^{(ij)} \lambda +c_n^{(ij)},
\end{equation*}
where
\begin{equation*}
   c_k^{(ij)} = \sum_{\beta \in J_{k,n}\{i\}}  {\rm GDet}_{{\rm P}\mid_{\beta} }\left(   \left(  (A^*A)_{\cdot i}(a^{*}_{\cdot j})  \right)^{\beta}_{\beta}\right)
\end{equation*}
for $k=1,2,\ldots,n$.
\end{corollary}

\begin{proof}
Let $\widehat{A}= (A^*A)_{\cdot i}(a_{\cdot j}^*) \in \mathbb{H}^{n \times n}$.
Using \cite[Theorem 3.9]{PgeneralizedDetQuat}, we derive
\begin{equation}\label{GdetplaAAajexpcorllaryeq001}
   {\rm GDet}_{{\rm P}}
 (\lambda I_n+ \widehat{A}) =
   {\rm GDet}_{{\rm P}}
   \left( (\lambda I_n+\widehat{A})_{\cdot i}(a_{\cdot j}^*) \right) +
    {\rm GDet}_{{\rm P}}
   \left( (\lambda I_n+\widehat{A})_{\cdot i}( \lambda e_{i} ) \right),
\end{equation}
where $ e_{i} \in \mathbb{H}^{n\times 1}$ is the $i$-th standard unit column vector.
Let $\gamma= [n] \setminus \{ i \}$ and
\begin{equation*}
  B =\big(\widehat{A} \big)^{\gamma}_{\gamma} \in \mathbb{H}^{(n-1) \times (n-1)}.
\end{equation*}
Since $\lambda \in \mathbb{R}$, using Theorem \ref{charapolyzhanGdetPTh}, we obtain that
\begin{equation}\label{GdetplaAAajexpcorllaryeq002}
\begin{aligned}
    {\rm GDet}_{{\rm P}}\left( (\lambda I_n+ \widehat{A} )_{\cdot i}( \lambda e_{i} ) \right)=&
    \lambda \cdot
    {\rm GDet}_{{\rm P}\mid_{\gamma}}  (\lambda I_{n-1}+ B)
    \\ =&
  \lambda \cdot \left(
  \lambda^{n-1} + b_1  \lambda^{n-2} +\cdots+  b_{n-2}  \lambda +b_{n-1}
  \right)
     \\ =&
  \lambda^{n} + b_1  \lambda^{n-1} +\cdots+  b_{n-2}  \lambda^2 +b_{n-1}\lambda,
\end{aligned}
\end{equation}
where
$ b_k = \sum_{\alpha \in I_{k,[n]\setminus\{i\}}} {\rm GDet}_{{\rm P}\mid_{\alpha}}\big(B^{\alpha}_{\alpha}\big)$
for $k=1,\ldots,n-1$,  and that
\begin{equation}\label{GdetplaAAajexpcorllaryeq003}
   {\rm GDet}_{{\rm P}}
 (\lambda I_n+ \widehat{A})  = \lambda^{n} + d_1  \lambda^{n-1} +\cdots+  d_{n-1}  \lambda +d_n,
\end{equation}
where
$
  d_k =    \sum_{\alpha \in I_{k,n}} {\rm GDet}_{{\rm P}\mid_{\alpha}}\left(\big({\widehat{A}}\big)^{\alpha}_{\alpha}\right)
$
for $k=1,\ldots,n$.
Thus, we have
\begin{equation}\label{GdetplaAAajexpcorllaryeq005}
\begin{aligned}
d_k -b_k& =  \sum_{\alpha \in I_{k,n}} {\rm GDet}_{{\rm P}\mid_{\alpha}}\left(\big({\widehat{A}}\big)^{\alpha}_{\alpha}\right) ~  -  \sum_{\alpha \in I_{k,[n]\setminus\{i\}}} {\rm GDet}_{{\rm P}\mid_{\alpha}}\big(B^{\alpha}_{\alpha}\big)
\\&= \sum_{\alpha \in I_{k,n}\{i\}}  {\rm GDet}_{{\rm P}\mid_{\alpha } }\left(   \big({\widehat{A}}\big)^{\alpha }_{\alpha }\right)
= \sum_{\beta \in J_{k,n}\{i\}}  {\rm GDet}_{{\rm P}\mid_{\beta } }\left(   \big({\widehat{A}}\big)^{\beta }_{\beta }\right)
= c_k^{(ij)},
\end{aligned}
\end{equation}
where $k=1,2,\ldots,n-1$.
Since $\alpha=\{1,2,\ldots,n\}$ if $\alpha\in J_{n,n}\{i\}$, we have
\begin{equation}\label{GdetplaAAajexpcorllaryeq006}
c_n^{(ij)} =  {\rm GDet}_{{\rm P}\mid_{\alpha } }\left(   \big({\widehat{A}}\big)^{\alpha }_{\alpha }\right) =  {\rm GDet}_{{\rm P} }(   {\widehat{A}} )=d_n.
\end{equation}
Therefore, combining \eqref{GdetplaAAajexpcorllaryeq001}--\eqref{GdetplaAAajexpcorllaryeq006}, we obtain
\begin{align*}
 & {\rm GDet}_{{\rm P}}
\left( (\lambda I_n+A^*A)_{\cdot i}(a_{\cdot j}^*) \right)
 =
      {\rm GDet}_{{\rm P}}
   \left( (\lambda I_n+\widehat{A})_{\cdot i}(a_{\cdot j}^*) \right)
     \\
=&
      {\rm GDet}_{{\rm P}}
 (\lambda I_n+ \widehat{A}) -
    {\rm GDet}_{{\rm P}}
   \left( (\lambda I_n+\widehat{A})_{\cdot i}( \lambda e_{i} ) \right)
  \\= &(d_1 -b_1)  \lambda^{n-1} +\cdots+  (d_{n-1} -b_{n-1})  \lambda +d_n
 \\  =&c_1^{(ij)} \lambda^{n-1}  + \cdots +   c_{n-1}^{(ij)}\lambda +c_n^{(ij)},
\end{align*}
which completes the proof.
\end{proof}

\begin{remark}
Under the  hypothesis of Corollary \ref{GdetplaAAajexpcorllary},
if the rule \({\rm P}\) is chosen as \({\rm P}_{r\text{-}i}\),
then
\begin{equation}\label{GdetpAAajgexpeq}
 {\rm GDet}_{{{\rm P}_{r\text{-}i}}}
   \left( (\lambda I_n+A^*A)_{\cdot i}(a_{\cdot j}^*) \right)
   =  c_1^{(ij)} \lambda^{n-1} +  c_2^{(ij)} \lambda^{n-2} + \cdots +c_n^{(ij)},
\end{equation}
where
\begin{equation}\label{ckijGdetoaaabbeq}
   c_k^{(ij)} = \sum_{\beta \in J_{k,n}\{i\}}  {\rm GDet}_{{{\rm P}_{r\text{-}i}}\mid_{\beta}}\left(   \left(  (A^*A)_{\cdot i}(a^{*}_{\cdot j})  \right)^{\beta}_{\beta}\right)
\end{equation}
for $k=1,2,\ldots,n$. Furthermore,
if the rule ${\rm P}_{r\text{-}i}$ satisfies Item \eqref{PGdetspecaseremarkitem5} in Remark \ref{varimdetremark},
 then \eqref{GdetpAAajgexpeq} yields  \cite[Lemma 4.3]{Kyrchei2011DeterminantalMP} immediately.
\end{remark}

Let $A \in \mathbb{C}^{m\times k}$ with $k<m$, and let $b \in \mathbb{C}^{k\times 1}$. Set
\begin{equation*}
    N=(A^*A)_{\cdot i}(b) \in \mathbb{C}^{k\times k}, \quad
    M=N^{i,i} \in \mathbb{C}^{(k-1)\times (k-1)}.
\end{equation*}
If $\operatorname{rank}(N) \leq \operatorname{rank}(A)<k$, then ${\rm det}_{\mathbb{C}}(N)=0$.
If ${\rm det}_{\mathbb{C}}(M)=0$, then $\operatorname{rank}(M)<k-1$, and
\[
\operatorname{rank}(N) \leq \operatorname{rank}(M)+1 \leq k-1 <k,
\]
which implies ${\rm det}_{\mathbb{C}}(N)=0$.
Although this reasoning is straightforward over the complex field,
the analogous argument becomes nontrivial over the quaternions.
The following theorem extends this result to the quaternion skew field.

\begin{theorem}\label{GDETpriNeqzeroth}
Let $A \in \mathbb{H}^{m \times k}$,  $b\in \mathbb{H}^{k\times 1}$, $i\in[k]$, and $2 \leq k \leq m$.
 Set
\begin{equation*}
  N=(A^*A)_{\cdot i}(b) \in \mathbb{H}^{k \times k}, \quad
  M=N^{i,i} \in \mathbb{H}^{(k-1) \times (k-1)}.
\end{equation*}
\begin{enumerate}[(1)]
  \item If ${\rm Det}(M)\neq 0$ and ${\rm rank}(N) \leq {\rm rank}(A)< k$, then
  \begin{equation*}
    {\rm GDet}_{{\rm P}_{r\text{-}i}}(N) =0.
  \end{equation*}
  \item\label{GDETpriNeqzerothitem2} If ${\rm Det}(M)=0$, then
  \begin{equation}\label{GdepriNeqzeroeq002}
    {\rm GDet}_{{\rm P}_{r\text{-}i}}(N) =0.
  \end{equation}
\end{enumerate}
\end{theorem}

\begin{proof}
Let
\begin{equation*}
  A=[\alpha_1, \alpha_2, \ldots, \alpha_k] \in \mathbb{H}^{m \times k}, \quad b=[b_1,b_2,\ldots,b_k]^T \in \mathbb{H}^{k \times 1},
\end{equation*}
where $\alpha_1,\ldots,\alpha_k \in \mathbb{H}^{m \times 1}$ and $b_1,...,b_k  \in \mathbb{H}$. Then,
\begin{equation}\label{MAAgibeqtwoeqs}
  \begin{aligned}
 N&= (A^*A)_{\cdot i}(b)
 = \left[
    \begin{array}{ccccccc}
   A^* \alpha_1  & \ldots   &  A^* \alpha_{i-1}   & b &  A^* \alpha_{i+1} & \ldots    &  A^* \alpha_{k}\\
     \end{array}
  \right]
 \\
 & =\left[
    \begin{array}{ccccccc}
    \alpha_1^*  \alpha_1  & \ldots   &  \alpha_1^*  \alpha_{i-1}   & b_1 & \alpha_1^*  \alpha_{i+1} & \ldots    &  \alpha_1^*  \alpha_{k}\\
     \vdots & \ldots  &     \vdots  &  \vdots  &\vdots & \ldots  &     \vdots \\
        \alpha_{i-1}^*  \alpha_1  & \ldots   &  \alpha_{i-1}^*  \alpha_{i-1}   & b_{i-1} & \alpha_{i-1}^*  \alpha_{i+1} & \ldots    &  \alpha_{i-1}^*  \alpha_{k}\\
            \alpha_{i}^*  \alpha_1  & \ldots   &  \alpha_{i}^*  \alpha_{i-1}   & b_i & \alpha_{i}^*  \alpha_{i+1} & \ldots    &  \alpha_{i}^*  \alpha_{k}\\
            \alpha_{i+1}^*  \alpha_1  & \ldots   &  \alpha_{i+1}^*  \alpha_{i-1}   & b_{i+1} & \alpha_{i+1}^*  \alpha_{i+1} &  \ldots   &  \alpha_{i+1}^*  \alpha_{k}\\
               \vdots & \ldots  &     \vdots &  \vdots &  \vdots & \ldots  &     \vdots \\
                \alpha_{k}^*  \alpha_1  & \ldots   &  \alpha_{k}^*  \alpha_{i-1}   & b_k & \alpha_{k}^*  \alpha_{i+1} &   \ldots  &  \alpha_{k}^*  \alpha_{k}\\
    \end{array}
  \right]
   \in \mathbb{H}^{k \times k},
\end{aligned}
\end{equation}
and
  \begin{align*}
   M &=N^{i,i} =A_1^*A_1
  = \left[
    \begin{array}{cccccc}
   A_1^* \alpha_1  & \ldots   &  A_1^* \alpha_{i-1}    &  A_1^* \alpha_{i+1} & \ldots    &  A_1^* \alpha_{k}\\
     \end{array}
  \right]\\
  & =
   \left[
    \begin{array}{cccccc}
    \alpha_1^*  \alpha_1  & \ldots   &  \alpha_1^*  \alpha_{i-1}   & \alpha_1^*  \alpha_{i+1} &   \ldots  &  \alpha_1^*  \alpha_{k}\\
     \vdots & \ldots  &     \vdots &  \vdots & \ldots  &     \vdots \\
        \alpha_{i-1}^*  \alpha_1  & \ldots   &  \alpha_{i-1}^*  \alpha_{i-1}   & \alpha_{i-1}^*  \alpha_{i+1} &   \ldots  &  \alpha_{i-1}^*  \alpha_{k}\\
            \alpha_{i+1}^*  \alpha_1  & \ldots   &  \alpha_{i+1}^*  \alpha_{i-1}    & \alpha_{i+1}^*  \alpha_{i+1} &   \ldots  &  \alpha_{i+1}^*  \alpha_{k}\\
               \vdots & \ldots  &     \vdots &  \vdots & \ldots  &     \vdots \\
                \alpha_{k}^*  \alpha_1  & \ldots   &  \alpha_{k}^*  \alpha_{i-1}    & \alpha_{k}^*  \alpha_{i+1} &  \ldots   &  \alpha_{k}^*  \alpha_{k}\\
    \end{array}
  \right] \in \mathbb{H}^{(k-1) \times (k-1)},
  \end{align*}
where
\begin{equation*}
A_1= \left[
  \begin{array}{cccccc}
\alpha_1&  \ldots & \alpha_{i-1} &\alpha_{i+1}& \ldots& \alpha_k
  \end{array}
\right]
  \in  \mathbb{H}^{m \times {(k-1)}}.
\end{equation*}
Let ${\rm P}_{r\text{-}i}={\rm P}_{r\text{-}i}(S_k, \operatorname{last},
   \succ_{{\triangleright}})$,
   where $S_k$ is the symmetric group on $[k]$.
   For \(i\in[k]\), set \([k]_{i}:=[k]\setminus\{i\}\).
\begin{enumerate}[(1)]
  \item Since ${\rm Det}(M)\neq 0$, we have
  ${\rm rank}(M)= k-1$, and $A_1^*\alpha_1, \ldots, A_1^*\alpha_{i-1},A_1^*\alpha_{i+1}, \ldots, A_1^*\alpha_k$ are right linearly independent. Hence
 $
   \alpha_1, \ldots, \alpha_{i-1},\alpha_{i+1}, \ldots, \alpha_k
 $
  are right linearly independent. From
 ${\rm rank}(N) \leq  {\rm rank}(A)< k$, it follows that
  \begin{equation*}
 {k-1}=
 {\rm rank}(M) \leq {\rm rank}(N) \leq  {\rm rank}(A) <  k,
  \end{equation*}
  which implies
  \begin{equation*}
    {\rm rank}(N)={\rm rank}(A) =  k-1.
  \end{equation*}
   Therefore,
$
    A^*\alpha_1, \ldots, \,A^*\alpha_{i-1},\,A^*\alpha_{i+1}, \,\ldots, \, A^*\alpha_k
$
  are right linearly independent, and
  \begin{equation*}
    {\rm span}_{r}\big\{ A^*\alpha_d ~|~ d \in [k]_{i} \big\}=
\mathcal{R}_{r}(N).
     \end{equation*}
Therefore, there exist elements $q_d \in \mathbb{H}$ for all $d \in  [k]_{i} $ such that
  \begin{equation*}
 b  =  \sum_{d \in  [k]_{i} }  A^*\alpha_d  \cdot q_d.
  \end{equation*}
 Thus, using Lemma \ref{PgeneralizedDetQuatcor49}, we obtain
  \begin{equation}\label{beqringlinpreeqzeroeq}
  \begin{aligned}
    {\rm GDet}_{{\rm P}_{r\text{-}i}}(N) &=    {\rm GDet}_{{\rm P}_{r\text{-}i}}\left(   (A^*A)_{\cdot i} ( b )  \right)
   \\& =    {\rm GDet}_{{\rm P}_{r\text{-}i}}\left(   (A^*A)_{\cdot i}
    \left( \sum_{d \in  [k]_{i} }  A^*\alpha_d  \cdot q_d \right)  \right)
    =
    0.
  \end{aligned}
  \end{equation}

    \item
Let $t=\operatorname{rank}(M)$, and so $t<k-1$ since $\operatorname{Det}(M)=0$.

\begin{enumerate}[(I)]

\item
 Suppose that \(k=2\).
 Then \(\operatorname{rank}(M)=0\), which implies \(\alpha_d=0\) for \(d\in\{1,2\}\setminus\{i\}\).
Thus, \eqref{GdepriNeqzeroeq002} follows immediately from \eqref{MAAgibeqtwoeqs}.

\item Suppose that $k=3$.
 Then  ${\rm rank}(M)<2$.
\begin{enumerate}[(i)]
  \item Suppose that ${\rm rank}(M)=0$. Then $\alpha_{d} =0$ for any $d \in \{1,2,3\}\setminus{\{i\}}$, and so
\eqref{GdepriNeqzeroeq002} holds.
  \item Suppose that ${\rm rank}(M)=1$. Then there exists $d \in \{1,2,3\}\setminus{\{i\}}$ such that $\alpha_{d}  \neq 0$,
       and there exists $q\in \mathbb{H}$ such that $\alpha_{\widetilde{d}} = \alpha_{d} \cdot q$, where $\widetilde{d} \in \{1,2,3\}\setminus{\{i,d\}}$.
  Without loss of generality, assume that $i=1, d=2, \widetilde{d}=3$.
      Using Lemma \ref{PgeneralizedDetQuatTH35}, we have
        \begin{equation*}
             {\rm GDet}_{{\rm P}_{r\text{-}1}}(N)= L_{11}b_1+  L_{21}b_2+ L_{31}b_3,
        \end{equation*}
        where $L_{11}   ={\rm Det}(N^{i,i})={\rm Det}(M)=0, $
        \begin{align*}
 L_{21}&=  -{\rm GDet}_{{\rm P}_{r\text{-}2}}
 \left[
   \begin{array}{cc}
   \alpha_{1}^*\alpha_{2}   &    \alpha_{1}^*\alpha_{3}  \\
      \alpha_{3}^*\alpha_{2}    &    \alpha_{3}^*\alpha_{3}  \\
   \end{array}
 \right]=
  -(\alpha_{3}^*\alpha_{3}  \alpha_{1}^*\alpha_{2}  -  \alpha_{1}^*\alpha_{3}    \alpha_{3}^*\alpha_{2}  )\\
  &= -\overline{q}\alpha_{2}^*\alpha_{2} q \alpha_{1}^*\alpha_{2}  + \alpha_{1}^*\alpha_{2} q  \overline{q}  \alpha_{2}^*\alpha_{2}
  =\alpha_{1}^*\alpha_{2}(- \overline{q}q \alpha_{2}^*\alpha_{2} + \overline{q}q  \alpha_{2}^*\alpha_{2} )=
  0,
\\
 L_{31}&=  -{\rm GDet}_{{\rm P}_{r\text{-}3}}
 \left[
   \begin{array}{cc}
   \alpha_{2}^*\alpha_{2}   &    \alpha_{2}^*\alpha_{3}  \\
      \alpha_{1}^*\alpha_{2}    &    \alpha_{1}^*\alpha_{3}  \\
   \end{array}
 \right]= - ( \alpha_{2}^*\alpha_{2} \alpha_{1}^*\alpha_{3} -       \alpha_{1}^*\alpha_{2} \alpha_{2}^*\alpha_{3})\\
 &  = -\alpha_{2}^*\alpha_{2} \alpha_{1}^*\alpha_{2} q+       \alpha_{1}^*\alpha_{2} \alpha_{2}^*\alpha_{2}q
 =  \alpha_{1}^*\alpha_{2} ( -\alpha_{2}^*\alpha_{2} q + \alpha_{2}^*\alpha_{2}q ) = 0.
\end{align*}
    Therefore, \eqref{GdepriNeqzeroeq002} holds.
\end{enumerate}

\item Suppose that $4\leq k \leq m$.
    Assume that
    $      A_1^*\alpha_{s_1},\,A_1^*\alpha_{s_2},\,\ldots,\,A_1^*\alpha_{s_t}$ are right linearly independent, where $s_1,s_2,\ldots,s_{t} \in [k]_{i}$ and $s_1<s_2<\cdots<s_{t}$.
    Then,
    \begin{equation}\label{mathscrLeqA1as1eq}
     \mathscr{L} :={\rm span}_{r}\{A_1^*\alpha_{s_1},\,A_1^*\alpha_{s_2},\,\ldots,\,A_1^*\alpha_{s_t} \} =  \mathcal{R}_{r}(M).
    \end{equation}

   \begin{enumerate}[(i)]
     \item Suppose that \(b\in  \mathscr{L}\).
     Then, arguing as in \eqref{beqringlinpreeqzeroeq}, we obtain \eqref{GdepriNeqzeroeq002}.

     \item Suppose that  $b \notin    \mathscr{L}$.
            Using Lemma \ref{PgeneralizedDetQuatTH35}, we have
         \begin{equation*}
             {\rm GDet}_{{\rm P}_{r\text{-}i}}(N)= L_{1i}b_1+  L_{2i}b_2+\cdots +L_{ki}b_k,
         \end{equation*}
         where
\begin{equation*}
  L_{ji}=\begin{cases}
    {\rm Det}(N^{i,i}), & j=i,\\[1mm]
    -{\rm GDet}_{{\rm P}_{r\text{-}j}}
    \left(\big(N_{j\cdot}
    (  n_{i \cdot})\big)^{i,i}\right), & j \in [k]_i.
  \end{cases}
\end{equation*}
Here,
$n_{i \cdot}$ denotes the $i$-th row of $N$,  and
$        \operatorname{P}_{r\text{-}j}$ is  given by \eqref{PgeneralizedDetQuatTH35eq01}  for each $j\in [k]_{i}$.
Consequently, $L_{ii}={\rm Det}(N^{i,i})={\rm Det}(M)=0$.
Therefore, it remains to prove that $L_{ji}=0$ for each $j \in [k]_i$.
Let $W=A_2^*A_2$, where
\begin{equation*}
  A_2= (A_1)_{\cdot j}(\alpha_i)=
      \left[
      \begin{array}{ccccccc}
            \alpha_1  &
     \ldots &
         \alpha_{j-1}  &
          \alpha_{i} &
          \alpha_{j+1}  &
   \ldots  &
          \alpha_{k}
            \end{array}
    \right] \in \mathbb{H}^{m  \times (k-1)}.
\end{equation*}
Then,
\begin{equation}\label{VjiA2A2gaplieq}
   \begin{aligned}
V_{ji}&:= \big(N_{j\cdot}
    (  n_{i \cdot})\big)^{i,i} =  \big(N_{j\cdot}
    (  \alpha_i^*  A  )\big)^{i,i} =    W_{\cdot j}(A_2^* \alpha_j)  =
   A_2^*   A_1=
    \\&=
    A_2^*
      \left[
      \begin{array}{ccccccc}
            \alpha_1  &
     \ldots &
         \alpha_{j-1}  &
          \alpha_{j} &
          \alpha_{j+1}  &
   \ldots  &
          \alpha_{k}
            \end{array}
    \right]\in \mathbb{H}^{(k-1) \times (k-1)}.
   \end{aligned}
   \end{equation}

 \begin{enumerate}[(i*)]
   \item Suppose that $j \in [k] \setminus \{ s_1,\ldots,s_t,i\}$.
 Using \eqref{mathscrLeqA1as1eq}, we obtain  that
   $  \alpha_{s_1}, \alpha_{s_2},\ldots, \alpha_{s_t}$
     are right linearly independent, and that
      \begin{equation*}
        {\rm span}_{r}\{\alpha_{s_1}, \alpha_{s_2},\ldots, \alpha_{s_t}\} = \mathcal{R}_{r}(A_1).
      \end{equation*}
 Since $ \widehat{V}=[\alpha_{s_1}, \alpha_{s_2},\ldots, \alpha_{s_t}]^*[\alpha_{s_1}, \alpha_{s_2},\ldots, \alpha_{s_t}] \in \mathbb{H}^{t \times t}   $
is a submatrix of $V_{ji}$, we have
     \begin{equation*}
  t= {\rm rank} (\widehat{V})  \leq  {\rm rank}(V_{ji}) \leq {\rm rank}(A_1) = t,
     \end{equation*}
  which implies ${\rm rank}(V_{ji})=t$ and
  \begin{equation*}
   {\rm span}_r \left\{
 A_2^*  \alpha_{s_1}, \,
 A_2^*  \alpha_{s_2}, \,
      \ldots, \,
 A_2^*   \alpha_{s_t} \right \}
   =\mathcal{R}_{r}(V_{ji}).
  \end{equation*}
  Therefore, there exist elements  $\widehat{q}_{d} \in \mathbb{H}$ for $d=1,\ldots,t$ such that
  \begin{equation*}
 (V_{ji})_{\cdot j }= \sum_{d=1}^{t}
     \big(  A^*_2 \alpha_{s_d} \big)
  \cdot  \widehat{q}_{d}  =\sum_{d=1}^{t}
 W
_{\cdot \, s_d }  \cdot  \widehat{q}_{d}  .
  \end{equation*}
 Since $  A_2^* \alpha_j=(V_{ji})_{\cdot j } $, using \eqref{VjiA2A2gaplieq} and Lemma \ref{PgeneralizedDetQuatcor49}, we obtain
\begin{equation}\label{LjiGdVjilineeqzeroeq}
  \begin{aligned}
    L_{ji}&=-{\rm GDet}_{{\rm P}_{r\text{-}j}}
    \left(V_{ji}\right)=
     -{\rm GDet}_{{\rm P}_{r\text{-}j}}
    \big( W_{j \cdot} (  A_2^* \alpha_j )
    \big)
   \\& =
    -{\rm GDet}_{{\rm P}_{r\text{-}j}}
    \left( W_{\cdot j } \left(\sum_{d=1}^{t}
W
_{\cdot \, s_d }  \cdot  \widehat{q}_{d} \right)
    \right)=0.
  \end{aligned}
 \end{equation}

\item
Suppose that $j\in \{ s_1,\ldots,s_t\}$.
Equivalently, there exists $g \in \{1,\ldots,t\}$ such that $s_g=j$.
Moreover, $\operatorname{rank}(A)\le t+1$; otherwise, this would contradict $\operatorname{rank}(M)=t$.
Since
    \begin{equation*}
   \widehat{W}=    [\alpha_{s_1},\ldots,\alpha_{s_{g-1}},\alpha_{s_{g+1}} ,\ldots, \alpha_{s_t}]^* [\alpha_{s_1},\ldots,\alpha_{s_{g-1}},\alpha_{s_{g+1}} ,\ldots, \alpha_{s_t}] \in \mathbb{H}^{(t-1) \times (t-1)}
    \end{equation*}
is a submatrix of $W$,  if follows that
\begin{equation*}
 t-1  = {\rm rank} \widehat{W}  \leq    {\rm rank}(W)  \leq  {\rm rank}(A)  \leq t+1.
\end{equation*}
We therefore consider the following three cases:

\begin{itemize}
  \item[Case 1:] \label{GDETpriNeqzerothitem2proofitemi*} Suppose that ${\rm rank}(W)  = t+1$. Then ${\rm rank}(A) =t+1$.
   Since the $t-1$ column vectors
   \begin{equation}\label{apls1sg1s1stveceq}
     \alpha_{s_1},\ldots,\alpha_{s_{g-1}},\alpha_{s_{g+1}} ,\ldots, \alpha_{s_t}
   \end{equation}
    are right linearly independent, there is exactly one index $u \in [k] \setminus \{s_1,\ldots,s_t,i\}$
    such that the $t+1$ column vectors
   \begin{equation*}
      \alpha_{s_1},\ldots,\alpha_{s_{g-1}},\alpha_{s_{g+1}} ,\ldots, \alpha_{s_t}, \alpha_{i}, \alpha_{u}
   \end{equation*}
   are right linearly independent;
   otherwise, this would contradict ${\rm rank}(M) =t$.
  Therefore,
   the $t$ vectors
   \begin{equation*}
     \alpha_{s_1},\ldots,\alpha_{s_{g-1}},\alpha_{s_{g+1}} ,\ldots, \alpha_{s_t}, \alpha_{u}
   \end{equation*}
    are right linearly independent, and
  \begin{equation*}
{\rm span}_r\big\{  \alpha_{s_1},\ldots,\alpha_{s_{g-1}},\alpha_{s_{g+1}} ,\ldots, \alpha_{s_t} ,\alpha_{u}
 \big\} = \mathcal{R}_{r}(A_1)= {\rm span}_r\big\{  \alpha_{s_1} ,\ldots,  \alpha_{s_t} \big\}.
\end{equation*}
There exist elements $\widetilde{q}_d\in \mathbb{H}$ for $k=1,\ldots,g-1,g+1,\ldots,t,u$ such that
\begin{equation*}
  \alpha_j = \sum_{d=1,\ldots,g-1,g+1,\ldots,t}  \alpha_{s_d}
   \cdot  \widetilde{q}_d  + \alpha_{u}
   \cdot   \widetilde{q}_u .
\end{equation*}
Hence,
\begin{equation*}
 A_2^* \alpha_j =
 \sum_{d=1,\ldots,g-1,g+1,\ldots,t}   A_2^* \alpha_{s_d} \cdot \widetilde{q}_d  +  A_2^* \alpha_{u}
  \cdot  \widetilde{q}_u.
\end{equation*}
Therefore, by an argument similar to that in \eqref{LjiGdVjilineeqzeroeq}, we obtain \(L_{ji}=0\).

    \item[Case 2:]  Suppose that  ${\rm rank}(W) = t-1$.
    Then ${\rm rank}(A_2) = t-1$. Thus, all the $t-1$ vectors in \eqref{apls1sg1s1stveceq} are right linearly independent, and
      \begin{equation}\label{spans1sgsteqA2Req}
  {\rm span}_r\big\{
       \alpha_{s_1},\ldots,\alpha_{s_{g-1}},\alpha_{s_{g+1}} ,\ldots, \alpha_{s_t}   \big\}=
\mathcal{R}_{r}(A_2).
\end{equation}
Without loss of generality, assume that $i<j$. Set
\begin{align*}
 N_1  &= V_{ji}= (A_2^*A_2)_{\cdot j}(\beta) \in \mathbb{H}^{(k-1) \times (k-1)}, \\
   M_1&= (N_1)^{j,j}= A_3^*  A_3 \in \mathbb{H}^{(k-2) \times (k-2)},
\end{align*}
where
$\beta =A_2^* \alpha_j$ and
\begin{equation}\label{dealphaialpjA3eq}
  A_3    = \left[
      \begin{array}{ccccccccc}
            \alpha_1  &
                 \ldots &
          \alpha_{i-1} &
               \alpha_{i+1} &
                  \ldots &
         \alpha_{j-1}  &
          \alpha_{j+1}  &
   \ldots  &
          \alpha_{k}
            \end{array}
    \right] \in \mathbb{H}^{m \times (k-2)} .
\end{equation}
Since $t < k-1$ by ${\rm Det}(M) =0$, using \eqref{spans1sgsteqA2Req} we  have
\begin{equation*}
  {\rm rank}(A_3) = t-1 < k-2.
\end{equation*}
Hence, ${\rm Det}(M_1)=0$.
Since the base case has already been established, we assume that the assertion in Item \eqref{GDETpriNeqzerothitem2} of Theorem \ref{GDETpriNeqzeroth} holds for \(k-1\).  Then we obtain
\begin{equation*}
    L_{ji}=-{\rm GDet}_{{\rm P}_{r\text{-}j}}
    \left(V_{ji}\right)=-{\rm GDet}_{{\rm P}_{r\text{-}j}}
    \left( N_1\right)=0.
\end{equation*}

\item[Case 3:]  Suppose that  ${\rm rank}(W)=t$. Then ${\rm rank}(A_2)=t$.
Since the \(t-1\) column vectors in \eqref{apls1sg1s1stveceq} are right linearly independent and are columns of \(A_2\), we consider the following two subcases:

\begin{itemize}
  \item[Case 3.1]  Suppose that  there exists $ u \in [k] \setminus \{s_1,\ldots,s_t,i\}$ such that
  \begin{equation*}
  \alpha_{u} \notin {\rm span}_r \{  \alpha_{s_1},\ldots,\alpha_{s_{g-1}},
  \alpha_{s_{g+1}} ,\ldots, \alpha_{s_t}\}.
  \end{equation*}
  Then,  the $t$ column vectors
  \begin{equation}\label{alphas1sgsgstuvectorseq}
     \alpha_{s_1},\ldots,\alpha_{s_{g-1}},
  \alpha_{s_{g+1}} ,\ldots, \alpha_{s_t}, \alpha_{u}
  \end{equation}
  are right linearly independent.
 Thus, since ${\rm rank}(A_1)={\rm rank}(M) =t$, we have
  \begin{equation*}
  {\rm span}_r \{  \alpha_{s_1},\ldots,\alpha_{s_{g-1}},\alpha_{s_{g+1}} ,\ldots, \alpha_{s_t}, \alpha_{u}\}
   =  \mathcal{R}_{r}(A_1)=   {\rm span}_r \{  \alpha_{s_1} ,\ldots, \alpha_{s_t}
  \} .
  \end{equation*}
  Hence, \(\alpha_j\) can be expressed as a right linear combination of the vectors in \eqref{alphas1sgsgstuvectorseq}.
Then,  arguing as in Case 1, we obtain \(L_{ji}=0\).

 \item[Case 3.2]  Suppose that for any $ u \in [k] \setminus \{s_1,\ldots,s_t,i\}$,
  \begin{equation*}
  \alpha_{u} \in {\rm span}_r \{  \alpha_{s_1},\ldots,\alpha_{s_{g-1}},\alpha_{s_{g+1}} ,\ldots, \alpha_{s_t}\}.
  \end{equation*}
Then,
 the $t$   column vectors
\begin{equation*}
  \alpha_{s_1},\ldots,\alpha_{s_{g-1}},
  \alpha_{s_{g+1}} ,\ldots, \alpha_{s_t}, \alpha_{i}
\end{equation*}
are right linearly independent.
Therefore,
\begin{equation*}
   {\rm span}_r \{  \alpha_{s_1},\ldots,\alpha_{s_{g-1}},\alpha_{s_{g+1}} ,\ldots, \alpha_{s_t}\}
   = \mathcal{R}_{r}(  A_3  )  ,
\end{equation*}
where $A_3$ is given by \eqref{dealphaialpjA3eq}.
Hence,  ${\rm rank}(A_3)= t-1$.
Furthermore, arguing as in Case 2 and using induction,
we obtain \(L_{ji}=0\).
\end{itemize}
\end{itemize}
 \end{enumerate}
   \end{enumerate}
\end{enumerate}
Thus, the desired result holds in all cases, completing the proof.
\end{enumerate}
\end{proof}

\begin{remark}
Let $A \in \mathbb{H}^{m \times n}$ with ${\rm rank}(A)< k$ and $2 \leq k \leq n$. For  $i,j \in [n]$ and $\beta \in J_{k,n}\{i\}$,
let
\begin{equation*}
  N=\left((A^*A)_{\cdot i} (a_{\cdot j}^*)\right)^{\beta}_{\beta}
   \in \mathbb{H}^{k \times k}  \quad
  \text{and}  \quad
  M=N^{i,i}=\left(\left((A^*A)_{\cdot i} (a_{\cdot j}^*)\right)^{\beta}_{\beta}\right)^{i,i}  \in \mathbb{H}^{{(k-1)} \times {(k-1)}}.
\end{equation*}
Set $B= A_{\beta} \in \mathbb{H}^{k \times k}$.
Then  ${\rm rank}(B) \leq {\rm rank}(A) < k$, and
\begin{equation*}
  N=\left((A^*A)_{\cdot i} (a_{\cdot j}^*)\right)^{\beta}_{\beta} = ( B^*B)_{\cdot i} (b^*_{\cdot j}),
\end{equation*}
where $b^*_{\cdot j}$ is the $j$-th column of $B^*$.
Combining \cite[Lemma 4.1]{Kyrchei2011DeterminantalMP},
i.e.,
\begin{equation}\label{rankNleqrankBeq}
  {\rm rank}(N) \leq {\rm rank}(B),
\end{equation}
 and Theorem \ref{GDETpriNeqzeroth}, we obtain
\begin{equation}\label{GDETNrieqzerobetaeq}
  {\rm GDet}_{{\rm P}_{r\text{-}i}} (N)=0,
\end{equation}
where \(\operatorname{P}_{r\text{-}i}\) is a right-order cycle representation rule for the symmetric group on \(\beta\).
Then, \eqref{GDETNrieqzerobetaeq} further yields
\[
\operatorname{cdet}_i(N)=0,
\]
which is an important step in the proof of \cite[Theorem 4.5]{Kyrchei2011DeterminantalMP}.
Moreover, note that
when $k={\rm rank}(A)+1$ and ${\rm det}(M)=0$, there exists a case where
${\rm rank}(N) > {\rm rank}(M)$;
that is,
the sets of basis columns  of $N$ and $M$ are not the same.
For example, let $i=j=1$, $\beta =\{1,2,3\}$,  and
\begin{equation*}
  A= \left[
       \begin{array}{ccc}
         1 & 0 & 0 \\
         0 & 1 & 1 \\
         0 & 0 & 0 \\
       \end{array}
     \right].
\end{equation*}
A simple calculation yields  $k={\rm rank}(A)+1=3$,
\begin{equation*}
    N=
    \big( (A^*A)_{\cdot 1}(a^{*}_{\cdot 1}) \big)^{\beta}_{\beta}
   =
    \left[
       \begin{array}{ccc}
1 & 0 & 0\\
0 & 1 & 1\\
0 & 1 & 1\\
       \end{array}
     \right],\quad
     M=N^{1,1}=
   \left[
       \begin{array}{cc}
1 & 1\\
 1 & 1\\
       \end{array}
     \right].
\end{equation*}
Then, ${\rm det}(M)=0$ and
$
    {\rm rank}(N)=2> 1={\rm rank}(M).
$
\end{remark}

The following theorem is the main result of this paper.
It provides the \({\rm P}\)-generalized determinant representation of the MP inverse of an arbitrary quaternion matrix.

\begin{theorem}\label{MPlimiterepredecTH}
Let \(A\in\mathbb{H}^{m\times n}\) with \(\operatorname{rank}(A)=r\).
For each \(i\in[n]\), let \(\mathrm{P}_{r\text{-}i}\) be a right-order cycle representation rule on \(S_n\), and for each \(j\in[m]\),
let \(\mathrm{P}_{l\text{-}j}\) be a left-order cycle representation rule on \(S_m\).
 If
$
  A^{\dag}=\left[a^{\dag}_{ij} \right] \in \mathbb{H}^{n \times m},
$
then
\begin{align}
  a^{\dag}_{ij}&= \frac{\sum \limits_{\beta \in J_{r,n}\{i\}}   {\rm GDet}_{{\rm P}_{r\text{-}i} \mid_{\beta}}  \left( \left((A^*A)_{\cdot i} (a_{\cdot j}^*)\right)^{\beta}_{\beta}\right)}
  {\sum \limits_{\beta \in J_{r,n}}
 {\rm Det}  \left(  (A^*A)^{\beta}_{\beta}  \right)}
 \label{MPlimiterepredecTHresueq001}  \\&=\frac{\sum \limits_{\alpha \in I_{r,m}\{j\}}   {\rm GDet}_{{\rm P}_{l\text{-}j}\mid_{\alpha}}\left(  \big((AA^*)_{j \cdot} (a_{ i \cdot}^*)\big)^{\alpha}_{\alpha} \right)}
     {\sum \limits_{\alpha \in I_{r,m}}
      {\rm Det}  \left(  (AA^*)^{\alpha}_{\alpha}  \right)},
    \label{MPlimiterepredecTHresueq002}
\end{align}
where $i=1,\ldots,n$ and $j=1,\ldots,m$.
\end{theorem}

\begin{proof}
Since $A^*A \in \mathbb{H}^{n\times n}$ is Hermitian, using \eqref{quamHerchapolyeq} we obtain
\begin{equation*}
   {\rm Det}(\lambda I_{n}+ A^*A) =  \lambda^{n} + d_1  \lambda^{n-1} +\cdots+  d_{n-1}  \lambda +d_n,
\end{equation*}
where  $ \lambda \in \mathbb{R}$, and
\begin{equation*}
  d_k =   \sum_{\beta \in J_{k,n}} {\rm Det}\left((A^*A)^{\beta}_{\beta} \right)
\end{equation*}
for $k=1,\ldots,n$. If follows from ${\rm rank}_{D}(A^*A)={\rm rank}(A)=r$ that  $d_k=0$ for $k>r$.
 Applying \cite[Theorem 5.3.6 (c)]{rodman2014topics} (i.e., the spectral theorem for quaternion Hermitian matrices) and \cite[Remark 4.11 (5)]{PgeneralizedDetQuat} to $\lambda I_{n}+ A^*A$ yields
\begin{equation*}
   d_{r}=\lambda_1\cdots\lambda_r \neq 0,
\end{equation*}
where $\lambda_1,\ldots,\lambda_r$ are
the $r$  positive real right eigenvalues of $A^*A$,
counted with multiplicity.
Then
\begin{equation}\label{MPlimiterepredecTHeq001}
     {\rm Det}(\lambda I_{n}+ A^*A) =  \lambda^{n} + d_1  \lambda^{n-1} +\cdots+  d_{r}  \lambda^{n-r},
\end{equation}
where $d_{r}\neq 0$.
Moreover, using \eqref{GdetpAAajgexpeq}, we obtain
\begin{equation}
 {\rm GDet}_{{{\rm P}_{r\text{-}i}}}
   \left( (\lambda I_n+A^*A)_{\cdot i}(a_{\cdot j}^*) \right)
   =  c_1^{(ij)} \lambda^{n-1} +  c_2^{(ij)} \lambda^{n-2} + \cdots +c_n^{(ij)},
\end{equation}
where $c_k^{(ij)}$ is given in \eqref{ckijGdetoaaabbeq} for $k=1,\ldots,n$.
Using \eqref{rankNleqrankBeq}, we derive
\begin{equation*}
  {\rm rank}\left((  (A^*A)_{\cdot i}(a^{*}_{\cdot j})  )^{\beta}_{\beta}\right) \leq
  {\rm rank}
  \left(A_{\beta} \right)
  \leq  {\rm rank}
  (A)  \leq r .
\end{equation*}
Then, for  $k>r$, using \eqref{GDETNrieqzerobetaeq},  we have
 \begin{equation*}
 c_k^{(ij)}= \sum_{\beta \in J_{k,n}\{i\}}   {\rm GDet}_{{{\rm P}_{r\text{-}i}}\mid_{\beta}}\left(   \left(  (A^*A)_{\cdot i}(a^{*}_{\cdot j})  \right)^{\beta}_{\beta}\right) = 0.
 \end{equation*}
Therefore,
\begin{equation}\label{MPlimiterepredecTHeq002}
   {\rm GDet}_{{{\rm P}_{r\text{-}i}}}
   \left( (\lambda I_n+A^*A)_{\cdot i}(a_{\cdot j}^*) \right)
   =  c_1^{(ij)} \lambda^{n-1} +  c_2^{(ij)} \lambda^{n-2} + \cdots +c_r^{(ij)} \lambda^{n-r}.
\end{equation}
Consequently, for $i\in[n]$ and $j\in[m]$, using \eqref{MPlimiterepredecTHeq001} and \eqref{MPlimiterepredecTHeq002}, we obtain
  \begin{equation}\label{MPlimiterepredecTHeq003}
  \begin{aligned}
   &  \lim_{\lambda \to 0}
    \frac{ {\rm GDet}_{{{\rm P}_{r\text{-}i}}}
   \left( (\lambda I_n+A^*A)_{\cdot i}(a_{\cdot j}^*) \right)}{ {\rm Det}(\lambda I_{n}+ A^*A)}\\
 =  & \lim_{\lambda \to 0} \frac{  c_1^{(ij)} \lambda^{n-1} +  c_2^{(ij)} \lambda^{n-2} + \cdots +c_r^{(ij)} \lambda^{n-r}}{ \lambda^{n} + d_1  \lambda^{n-1} +\cdots+  d_{r}  \lambda^{n-r} }
     = \frac{c_r^{(ij)}}{d_{r}}.
  \end{aligned}
\end{equation}
For any $i\in[n]$, let ${\rm P}_{r\text{-}i}={\rm P}_{r\text{-}i}(S_n, {\rm last}, \succ_{{\triangleright}})$,  and for each $j \in  [n]_i:=[n]\setminus \{i\}$, let $\operatorname{P}_{r\text{-}j}^{(i)}$
denote the right-order cycle representation rule $\operatorname{P}_{r\text{-}j}$ given in \eqref{PgeneralizedDetQuatTH35eq01}.
Since $\lambda I_n+ A^*A$ is invertible for any $\lambda >0$,
 it follows from \cite[Theorem 5.1]{PgeneralizedDetQuat}  that
  \begin{equation}\label{MPlimiterepredecTHeq004}
(\lambda I_n+ A^*A)^{-1} = \dfrac{1}{\operatorname{Det}(\lambda I_n+ A^*A)}    \left[
 \begin{array}{ccc}
          L_{11}   & \cdots  & L_{n1} \\
       \vdots  &   \cdots  & \vdots\\
        L_{1n}   & \cdots  & L_{nn}
 \end{array}
 \right],
  \end{equation}
 where
\begin{equation*}
      L_{ji}=\begin{cases}
   \operatorname{Det}\big((\lambda I_n+ A^*A)^{i,i}\big), & j=i,\\[1mm]
   -\operatorname{GDet}_{\operatorname{P}_{r\text{-}j}^{(i)}}\left(\big((\lambda I_n+ A^*A)_{j\cdot}(b_{i\cdot})\big)^{i,i}\right), & j\in [n]_{i},
    \end{cases}
\end{equation*}
for $i=1,...,n$,
and $b_{i\cdot}$ is the $i$-th row of $\lambda I_n+ A^*A$ for all $i \in[n]$.
Set $A^*=[a_{ij}^*] \in \mathbb{H}^{n\times m}$.
Therefore, using Lemmas \ref{Kyrchei2011DeterminantalMPTh313} and \ref{PgeneralizedDetQuatTH35} together with \eqref{MPlimiterepredecTHeq004} and \eqref{MPlimiterepredecTHeq003}, we  derive
\begin{align*}
A^{\dag}=&\lim_{\lambda \to 0}(\lambda I_n+ A^*A)^{-1} A^*
\\ =&
\lim_{\lambda \to 0}\dfrac{1}{\operatorname{Det}(\lambda I_n+ A^*A)}
           \left[
            \begin{array}{ccc}
          L_{11}   & \cdots  & L_{n1} \\
       \vdots  &   \cdots  & \vdots\\
        L_{1n}   & \cdots  & L_{nn}
            \end{array}
          \right]
               \left[
            \begin{array}{ccc}
          a_{11} ^*  & \cdots  & a_{1m} ^*\\
       \vdots  &   \cdots  & \vdots\\
        a_{n1}^*   & \cdots  &a _{nm}^*
            \end{array}
          \right]\\
=   &   \lim_{\lambda \to 0}       \left[
            \begin{array}{ccc}
         \dfrac{ {\rm GDet}_{{{\rm P}_{r\text{-}1}}}
   \left( (\lambda I_n+A^*A)_{\cdot 1}(a_{\cdot 1}^*) \right)}{ {\rm Det}(\lambda I_{n}+ A^*A)}   & \cdots  &
       \dfrac{ {\rm GDet}_{{{\rm P}_{r\text{-}1}}}
   \left( (\lambda I_n+A^*A)_{\cdot 1}(a_{\cdot m}^*) \right)}{ {\rm Det}(\lambda I_{n}+ A^*A)} \\
       \vdots  &   \cdots  & \vdots\\
       \dfrac{ {\rm GDet}_{{{\rm P}_{r\text{-}n}}}
   \left( (\lambda I_n+A^*A)_{\cdot n}(a_{\cdot 1}^*) \right)}{ {\rm Det}(\lambda I_{n}+ A^*A)}
      & \cdots  &
          \dfrac{ {\rm GDet}_{{{\rm P}_{r\text{-}n}}}
   \left( (\lambda I_n+A^*A)_{\cdot n}(a_{\cdot m}^*) \right)}{ {\rm Det}(\lambda I_{n}+ A^*A)}
            \end{array}
          \right]
\\=&
  \left[
            \begin{array}{ccc}
         \dfrac{c_r^{(11)}}{d_{r}}  & \cdots  &  \dfrac{c_r^{(1m)}}{d_{r}} \\
       \vdots  &   \cdots  & \vdots\\
       \dfrac{c_r^{(n1)}}{d_{r}}   & \cdots  & \dfrac{c_r^{(nm)}}{d_{r}}
            \end{array}
  \right],
\end{align*}
which implies that \eqref{MPlimiterepredecTHresueq001} holds.
 The proof of \eqref{MPlimiterepredecTHresueq002} is similar and is therefore omitted.
\end{proof}

\begin{remark}
If ${\rm P}_{l\text{-}j}$ and ${\rm P}_{r\text{-}i}$ satisfy Items \eqref{PGdetspecaseremarkitem4} and \eqref{PGdetspecaseremarkitem5} in Remark \ref{varimdetremark}, respectively,
then Theorem \ref{MPlimiterepredecTH} recovers \cite[Theorem 4.5]{Kyrchei2011DeterminantalMP},  the main result of \cite{Kyrchei2011DeterminantalMP}.
\end{remark}

\section{Applications} \label{Applicationssection}

Quaternion \(\eta\)-(skew-)Hermitian matrices have found applications in statistical multichannel processing and widely linear modeling \cite{horst2012generalization,took2011augmented,took2011unitary}. Subsequently, Rodman \cite{rodman2014topics} introduced quaternion \(\phi\)-(skew-)Hermitian matrices via a nonstandard involution, which generalize the \(\eta\)-(skew-)Hermitian case.

\begin{definition}\cite{rodman2014topics}
Let $\phi:\mathbb{H}\to\mathbb{H}$ be a map.
\begin{enumerate}
  \item[(1)] If $\phi$ satisfies
  \begin{equation*}
    \phi(\alpha\beta)=\phi(\beta)\phi(\alpha) \quad  \text{and}\quad
    \phi(\alpha+\beta)=\phi(\alpha)+\phi(\beta)
  \end{equation*}
  for all $\alpha,\beta\in\mathbb{H}$, then $\phi$ is called an \emph{anti-endomorphism}.
  Furthermore, the anti-endomorphism $\phi$ is called an \emph{involution} if $\phi^2$ is the identity map.

  \item[(2)]
Let $\{1,\mathbf{i},\mathbf{j},\mathbf{k}\}$ be the standard basis of $\mathbb{H}$, viewed as a four-dimensional real vector space.
Under this basis, the  involution $\phi$ admits the block-diagonal real matrix representation
     \begin{equation*}
  \phi   =  \left[
              \begin{array}{cc}
             1 &0 \\ 0& T
              \end{array}
            \right] \in \mathbb{R}^{4\times 4},
    \end{equation*}
where
\begin{enumerate}[(i)]
  \item either $T=-I_3$, in which case $\phi$ is called a \emph{standard involution};
  \item or $T\in\mathbb{R}^{3\times 3}$ is an orthogonal symmetric matrix with eigenvalues $\{1,1,-1\}$, in which case $\phi$ is called a \emph{nonstandard involution}.
\end{enumerate}

  \item[(3)] Let $\phi$ be a nonstandard involution and let $A=[a_{ij}]\in\mathbb{H}^{m\times n}$.
      Set
  \begin{equation*}
    \phi(A)=[\phi(a_{ij})]\in\mathbb{H}^{m\times n}
   \quad  \text{and}\quad
    A_\phi=\phi(A^{ T})\in\mathbb{H}^{n\times m}.
  \end{equation*}
\begin{enumerate}[(i)]
  \item If $m=n$ and $A=A_\phi$, then $A$ is called a $\phi$-Hermitian matrix.
  \item If $m=n$ and $A=-A_\phi$, then $A$ is called a $\phi$-skew-Hermitian matrix.
\end{enumerate}
\end{enumerate}
\end{definition}

\begin{remark}\label{phietarelationsramerk}
In particular, for each $\eta \in \{\mathbf{i}, \mathbf{j}, \mathbf{k}\}$, define the map
\begin{equation*}
  \phi_{\eta}: \mathbb{H} \rightarrow \mathbb{H}
  \quad \text{by} \quad x \mapsto \phi_{\eta}(x) = \eta^{-1} \overline{x} \eta.
\end{equation*}
It is straightforward to check that these three maps are nonstandard involutions on \(\mathbb{H}\).
For $A \in \mathbb{H}^{n \times n}$, set
\begin{equation*}
  A^{\eta} := \phi_{\eta}(\overline{A}) = -\eta A \eta
  \quad \text{and} \quad
  A^{\eta *} := A_{\phi_{\eta}} = -\eta A^* \eta.
\end{equation*}
An \(\eta\)-Hermitian matrix is defined by \(A = A^{\eta *}\),
and an \(\eta\)-skew-Hermitian matrix by \(A = -A^{\eta *}\) \cite{took2011unitary}.
\end{remark}

\begin{remark}
Let $\phi$ be a nonstandard involution on $\mathbb{H}$.
 According to \cite[Section 2.4]{rodman2014topics},
there exists a unique (up to negation) $\omega \in \mathbb{H}$ such that
\begin{equation}\label{btaunqiphimaineq}
  \omega^2=-1 \quad \text{and} \quad \phi(x) = \omega^{-1} \overline{x} \omega
\end{equation}
for  all  $x \in \mathbb{H}$.
Consequently, for $A \in \mathbb{H}^{m \times n}$, we have
\begin{equation}\label{phiAoverAAphiAgeg}
   \phi(A) = -\omega \overline{A} \omega \quad \text{and} \quad
   A_{\phi} = -\omega A^* \omega.
\end{equation}
\end{remark}

\begin{theorem}\label{GdetpahAAphiHerskewHerTh}
Let $A \in \mathbb{H}^{n \times n}$, let $\phi : \mathbb{H}\to\mathbb{H}$ be a nonstandard involution, and
let $\omega\in\mathbb{H}$ satisfy \eqref{btaunqiphimaineq}.
Then the following statements hold:
\begin{enumerate}[(1)]
  \item\label{GdetpahAAphiHerskewHerThitem1} $ {\rm GDet}_{{\rm P}} \big(\phi({A})\big) = - \omega   {\rm GDet}_{{\rm P}} (\overline{A}) \omega $ and
      $ {\rm GDet}_{{\rm P}} \big(-\phi(A)\big) = (-1)^{n+1} \omega   {\rm GDet}_{{\rm P}} (\overline{A}) \omega $;
  \item\label{GdetpahAAphiHerskewHerThitem2}   $ {\rm GDet}_{{\rm P}_{l}} \big(A_{\phi}\big) = - \omega   \overline{{\rm GDet}_{{\rm P}_{r'}} ({A})} \omega $ and
      $ {\rm GDet}_{{\rm P}_{l}} \big( - A_{\phi}\big) =  (-1)^{n+1}  \omega   \overline{{\rm GDet}_{{\rm P}_{r'}} ({A})} \omega $;
  \item\label{GdetpahAAphiHerskewHerThitem301}
  If $A$ is $\phi$-Hermitian,  then ${\rm GDet}_{{\rm P}_{l}} (A)  = - \omega   \overline{{\rm GDet}_{{\rm P}_{r'}} ({A})} \omega$;

   \item\label{GdetpahAAphiHerskewHerThitem302}
   If $A$ is $\phi$-skew-Hermitian, then ${\rm GDet}_{{\rm P}_{l}} (A) =  (-1)^{n+1}  \omega   \overline{{\rm GDet}_{{\rm P}_{r'}} ({A})} \omega $.
\end{enumerate}
\end{theorem}

\begin{proof}
\begin{enumerate}[(1)]
  \item Without loss of generality, assume that the rule ${\rm P}$ is a left-order cycle representation rule ${\rm P}_l$.
Using \eqref{phiAoverAAphiAgeg}, we have
\begin{equation}\label{GdetpphiAeqWgonAWeq}
  \begin{aligned}
 {\rm GDet}_{{\rm P}_l}(\phi(A))&=\sum\limits_{\sigma\in S_n} {\rm sgn}(\sigma)  f_{\phi(A)}(\sigma_l)
\\& = -\omega \left(\sum\limits_{\sigma\in S_n} {\rm sgn}(\sigma) f_{\overline{A}}(\sigma_l)  \right)\omega =
  - \omega   {\rm GDet}_{{\rm P}_l} (\overline{A}) \omega .
\end{aligned}
\end{equation}
Moreover, it follows from \eqref{GdetpphiAeqWgonAWeq} that
$ {\rm GDet}_{{\rm P}} \big(-\phi(A)\big) = (-1)^{n+1} \omega   {\rm GDet}_{{\rm P}} (\overline{A}) \omega $.

\item Using Item \eqref{GdetpahAAphiHerskewHerThitem1} and \cite[Theorem 3.13]{PgeneralizedDetQuat}, we obtain
\begin{equation}\label{GdetpahAAphiHerskewHerThitem2eq}
  \begin{aligned}
{\rm GDet}_{{\rm P}_{l}} \big(A_{\phi}\big) =
{\rm GDet}_{{\rm P}_{l}} \big(\phi{(A^T)}\big) =
- \omega   {\rm GDet}_{{\rm P}_{l}} ({A}^*) \omega
=
- \omega   \overline{{\rm GDet}_{{\rm P}_{r'}} ({A})} \omega.
\end{aligned}
\end{equation}
From \eqref{GdetpahAAphiHerskewHerThitem2eq},
we readily have
$ {\rm GDet}_{{\rm P}_{l}} \big( - A_{\phi}\big) =  (-1)^{n+1}  \omega   \overline{{\rm GDet}_{{\rm P}_{r'}} ({A})} \omega $.

\item Items \eqref{GdetpahAAphiHerskewHerThitem301} and \eqref{GdetpahAAphiHerskewHerThitem302} follow directly from the first and second equalities in Item \eqref{GdetpahAAphiHerskewHerThitem2}, respectively.
\end{enumerate}
\end{proof}

\begin{remark}
By Remark~\ref{phietarelationsramerk}, Item~\eqref{GdetpahAAphiHerskewHerThitem2} of Theorem~\ref{GdetpahAAphiHerskewHerTh} recovers \cite[Lemma 2.10]{kyrchei2019crameretaHer}, while Items~\eqref{GdetpahAAphiHerskewHerThitem301} and \eqref{GdetpahAAphiHerskewHerThitem302} recover
\cite[Lemma 2.11]{kyrchei2019crameretaHer}.
\end{remark}

Next, applying Theorem \ref{MPlimiterepredecTH}, we give
 determinantal representations for the MP inverses of three  special matrices $\phi(\overline{A})$, $A_{\phi}$, and $-A_{\phi}$ in terms of
the ${\rm P}$-generalized determinant.

\begin{theorem}\label{phiAAphinMPrefTH}
Let $A \in \mathbb{H}^{m \times n}$ with ${\rm rank}(A)= r$, let
 $\phi$ be a nonstandard involution on  $\mathbb{H}$,
 and let $\omega\in\mathbb{H}$ satisfy \eqref{btaunqiphimaineq}.
 Assume that for each \(i \in [n]\),
\({\rm P}_{r\text{-}i}\) is a right-order cycle representation rule on \(S_n\), and for each \(j \in [m]\), \({\rm P}_{l\text{-}j}\) is a left-order cycle representation rule on \(S_m\).
\begin{enumerate}[(1)]
  \item If $\big(\phi(\overline{A})\big)^{\dag}=[b_{ij}] \in \mathbb{H}^{n \times m}$, then
\begin{equation}\label{bijphiAlineMPeq}
  \begin{aligned}
  b_{ij}&= -\omega\, \frac{\sum \limits_{\beta \in J_{r,n}\{i\}}   {\rm GDet}_{{\rm P}_{r\text{-}i} \mid_{\beta}}  \left( \left((A^*A)_{\cdot i} (a_{\cdot j}^*)\right)^{\beta}_{\beta}\right)}
  {\sum \limits_{\beta \in J_{r,n}}
 {\rm Det}  \left(  (A^*A)^{\beta}_{\beta}  \right)}\,\omega
 \\
     &=-\omega\,\frac{\sum \limits_{\alpha \in I_{r,m}\{j\}}   {\rm GDet}_{{\rm P}_{l\text{-}j}\mid_{\alpha}}\left(  \big((AA^*)_{j \cdot} (a_{ i \cdot}^*)\big)^{\alpha}_{\alpha} \right)}
     {\sum \limits_{\alpha \in I_{r,m}}
      {\rm Det}  \left(  (AA^*)^{\alpha}_{\alpha}  \right)}\,\omega,
\end{aligned}
\end{equation}
where $i=1,\ldots,n$ and $j=1,\ldots,m$.

 \item If $({A}_{\phi})^{\dag}=[c_{ij}] \in \mathbb{H}^{m \times n}$, then
\begin{equation}\label{cijfAphiMPeq}
  \begin{aligned}
  c_{ij}&= -\omega\, \frac{\sum \limits_{\beta \in J_{r,n}\{j\}}
  {\rm GDet}_{{\rm P}_{l'\text{-}j} \mid_{\beta}}  \left( \left((A^*A)_{ j \cdot} (a_{i \cdot }^*)\right)^{\beta}_{\beta}\right)}
  {\sum \limits_{\beta \in J_{r,n}}
 {\rm Det}  \left(  (A^*A)^{\beta}_{\beta}  \right)}\,\omega
 \\
     &=-\omega\,\frac{\sum \limits_{\alpha \in I_{r,m}\{i\}}   {\rm GDet}_{{\rm P}_{r'\text{-}i}\mid_{\alpha}}\left(  \big((AA^*)_{ \cdot i} (a_{ \cdot j}^*)\big)^{\alpha}_{\alpha} \right)}
     {\sum \limits_{\alpha \in I_{r,m}}
      {\rm Det}  \left(  (AA^*)^{\alpha}_{\alpha}  \right)}\,\omega,
\end{aligned}
\end{equation}
where $i=1,\ldots,m$ and $j=1,\ldots,n$.

 \item If $(-{A}_{\phi})^{\dag}=[d_{ij}] \in \mathbb{H}^{m \times n}$, then
\begin{equation}\label{dijAmpphieq}
  \begin{aligned}
  d_{ij}&= \omega\, \frac{\sum \limits_{\beta \in J_{r,n}\{j\}}
  {\rm GDet}_{{\rm P}_{l'\text{-}j} \mid_{\beta}}  \left( \left((A^*A)_{ j \cdot} (a_{i \cdot }^*)\right)^{\beta}_{\beta}\right)}
  {\sum \limits_{\beta \in J_{r,n}}
 {\rm Det}  \left(  (A^*A)^{\beta}_{\beta}  \right)}\,\omega
 \\
     &=\omega\,\frac{\sum \limits_{\alpha \in I_{r,m}\{i\}}   {\rm GDet}_{{\rm P}_{r'\text{-}i}\mid_{\alpha}}\left(  \big((AA^*)_{ \cdot i} (a_{ \cdot j}^*)\big)^{\alpha}_{\alpha} \right)}
     {\sum \limits_{\alpha \in I_{r,m}}
      {\rm Det}  \left(  (AA^*)^{\alpha}_{\alpha}  \right)}\,\omega,
\end{aligned}
\end{equation}
where $i=1,\ldots,m$ and $j=1,\ldots,n$.
\end{enumerate}
\end{theorem}

\begin{proof}
\begin{enumerate}[(1)]
  \item For any $B\in \mathbb{H}^{n\times s}$,
   it follows from \eqref{phiAoverAAphiAgeg} that
      \begin{equation*}
        \phi(\overline{AB}) =  \phi(\overline{A})   \phi(\overline{B}).
      \end{equation*}
Therefore, using the above identity and \(\phi(A^*) = (\phi(A))^*\),
 it is straightforward to verify that
\begin{align*}
  &\phi(\overline{A})  \phi(\overline{A^{\dag}})  \phi(\overline{A}) = \phi(\overline{A}), \quad
    \phi(\overline{A^{\dag}})  \phi(\overline{A})  \phi(\overline{A^{\dag}}) = \phi(\overline{A^{\dag}}),\\
    & \big(\phi(\overline{A})  \phi(\overline{A^{\dag}})\big)^*= \phi(\overline{A})  \phi(\overline{A^{\dag}}), \quad
          \big(\phi(\overline{A^{\dag}})  \phi(\overline{A})\big)^*= \phi(\overline{A^{\dag}})  \phi(\overline{A}),
\end{align*}
  which imply
\begin{equation}\label{philinAMPeqeq}
  \big(\phi(\overline{A})\big)^{\dag}= \phi(\overline{A^{\dag}})=  - \omega  {A} ^{\dag} \omega.
\end{equation}
Applying Theorem \ref{MPlimiterepredecTH} to  \eqref{philinAMPeqeq} yields \eqref{bijphiAlineMPeq} immediately.

\item Let $A^{\dag}=\left[a^{\dag}_{ij} \right] \in \mathbb{H}^{n \times m}$.
Using \cite[Theorem 3.2]{he2017generalHer} (i.e., \((A_{\phi})^{\dag} = (A^{\dag})_{\phi}\)) and \eqref{phiAoverAAphiAgeg}, we have
\begin{equation*}
  (A_{\phi})^{\dag} = (A^{\dag})_{\phi}  =
    - \omega  {(A^{\dag})}^* \omega
  =   - \omega  {
  \left[
    \begin{array}{c}
    a^{\dag}_{ij}   \\
    \end{array}
  \right]
}^* \omega=
  - \omega  {
    \left[
    \begin{array}{c}
 \overline{a^{\dag}_{ji}}  \\
    \end{array}
  \right]
} \omega  \in \mathbb{H}^{m \times n},
\end{equation*}
which, together with Theorem \ref{MPlimiterepredecTH} and \cite[Theorem 3.13]{PgeneralizedDetQuat}, yields \eqref{cijfAphiMPeq}.

 \item
 Since \((-A_{\phi})^{\dag}= - (A_{\phi})^{\dag}\),
we obtain \eqref{dijAmpphieq} directly from \eqref{cijfAphiMPeq}.

\end{enumerate}
\end{proof}

\begin{remark}
Theorem~\ref{phiAAphinMPrefTH} extends the determinantal representations from \((A^{\eta})^{\dag}\), \((A^{\eta *})^{\dag}\), and \((-A^{\eta *})^{\dag}\) expressed via row-column determinants \cite[Corollary 2.15 and Remark 2.17]{kyrchei2019crameretaHer} to those of \(\big(\phi(\overline{A})\big)^{\dag}\), \((A_{\phi})^{\dag}\), and \((-A_{\phi})^{\dag}\) via the \(\mathrm{P}\)-generalized determinant.
\end{remark}

\section{Conclusions}\label{conclutionsection}
This paper establishes an expansion theorem for the characteristic polynomial of a square quaternion matrix under any cycle representation rule.
Building on this theorem, it derives the determinantal representation of the MP inverse for an arbitrary quaternion matrix within the framework of the \(\mathrm{P}\)-generalized determinant.
Furthermore,  we apply this representation to obtain the determinantal representations of the MP inverses for three classes of special matrices,
namely \(\phi(\overline{A})\), \(A_{\phi}\), and \(-A_{\phi}\).
 The study of determinantal representations for quaternion generalized inverses and their diverse applications offers several promising avenues for future research. In particular, we believe the following three aspects warrant further investigation:

\begin{enumerate}[(1)]
  \item
  To date, research on determinantal representations for generalized inverses over the quaternions has primarily relied on two approaches: the limit representation of generalized inverses and the construction of auxiliary matrices.
A highly promising direction for future work is to explore whether the classical determinantal representations over fields---derived via the Cauchy--Binet formula and full-rank factorization---can be successfully extended to the quaternion setting.
This extension is far from straightforward,
since the noncommutativity of quaternions substantially restricts the applicability of the Cauchy--Binet formula over quaternions \cite{liebendorfer2005heights,pendavingh2013skew}.

\item Since the MP inverse is one of the most classical generalized inverses, its determinantal representation can be used to derive determinantal representations of other quaternion generalized inverses \cite{Kyrchei2026}
    and to obtain explicit representations of solutions to Sylvester-type quaternion matrix equations \cite{Wang2026Review}.

  \item
The determinantal representations of the MP inverse  of $A_{\phi}$
can be applied to derive explicit representations of the $\phi$-Hermitian solutions to the following systems of quaternion matrix equations:
\begin{enumerate}[(i)]
  \item the systems in \cite{he2017generalHer}:
\[
\begin{cases}
A_{1}X-YB_{1}=C_{1},\\
A_{2}Z-YB_{2}=C_{2},\\
Z=Z_{\phi},
\end{cases}
\qquad
\begin{cases}
A_{1}X-YB_{1}=C_{1},\\
A_{2}Y-ZB_{2}=C_{2},\\
Z=Z_{\phi},
\end{cases}
\]
where $X$, $Y$, and $Z$ are unknowns;

\item  the systems in \cite{mehany2025analysis}:
\[
\begin{cases}
A_{11}Z(A_{11})_{\phi}=C_{11},\\
A_{22}Z(A_{22})_{\phi}=C_{22},\\
A_{33}Z=C_{33},\\
Z=Z_{\phi},
\end{cases}
\qquad
\begin{cases}
A_{11}Z(A_{11})_{\phi}=C_{11},\\
A_{22}Z(A_{22})_{\phi}=C_{22},\\
A_{33}Z(A_{33})_{\phi}=C_{33},\\
A_{44}Z(A_{44})_{\phi}=C_{44},\\
Z=Z_{\phi},
\end{cases}
\]
where $Z$ is the unknown.

\end{enumerate}

\end{enumerate}

\section*{Funding}
This work was  supported by the National Natural Science Foundation of China [grant number 12371023].

\section*{Declaration of Competing Interest}
The authors declare that they have no known competing financial interests or personal
relationships that could have appeared to influence the work reported in this paper.

\section*{Data Availability}
No data was used for the research described in the article.

\section*{Author contributions}
\noindent\textbf{Jiale Gao:} Conceptualization, Methodology, Formal analysis, Investigation, Writing -- Original Draft, Writing -- Review \& Editing.

\noindent \textbf{Qing-Wen Wang:} Methodology, Funding acquisition, Supervision, Writing -- Review \& Editing.

\end{document}